\documentclass[preprint,12pt,number]{elsarticle}
\usepackage[T1]{fontenc}
\usepackage{lmodern,amsmath,amssymb,amsthm,mathtools,microtype}
\usepackage[hidelinks,pdfauthor={Yu-Chia Lin},pdftitle={The Takagi Function and the Maximum Span of Interval Edge-Colorings}]{hyperref}
\newtheorem{theorem}{Theorem}[section]
\newtheorem{lemma}[theorem]{Lemma}
\newtheorem{proposition}[theorem]{Proposition}
\newtheorem{corollary}[theorem]{Corollary}
\theoremstyle{definition}\newtheorem{remark}[theorem]{Remark}
\newcommand{\pos}[1]{\left(#1\right)_+}
\newcommand{\W}{W^*}
\newcommand{\T}{\mathcal T}
\newcommand{\dist}{\operatorname{dist}}
\newcommand{\Lpot}{\mathcal L}
\newcommand{\ceil}[1]{\left\lceil #1\right\rceil}
\newcommand{\floor}[1]{\left\lfloor #1\right\rfloor}
\journal{Journal of Combinatorial Theory, Series B}
\begin{document}
\begin{frontmatter}
\title{The Takagi Function and the Maximum Span of Interval Edge-Colorings}
\author[ua]{Yu-Chia Lin\corref{cor1}}
\cortext[cor1]{Corresponding author.}
\ead{yuchialin@arizona.edu}
\affiliation[ua]{organization={Department of Physics, University of Arizona},
  addressline={1118 E. Fourth Street}, city={Tucson}, state={Arizona},
  postcode={85721}, country={USA}}
\begin{abstract}
Let $\T$ denote the Takagi function and set $D(n)=\ceil{n\T(1/n)}$. We prove that every interval-colorable simple graph $G$ on $n\ge2$ vertices with at least one edge has maximum span $W(G)\le\W(n):=2n-2-D(n)$, improving the classical bound $2n-4$ by an unbounded logarithmic term. At every even order $n$, equality is attained by $K_n$, resolving the complete-graph problem posed in 1990; at $n=2^q$, the maximum span is $2n-2-q$ and $K_n$ is the unique extremizer, with forced color multiplicities along the event path. At odd orders, the $n$-vertex maximum $M(n)$ satisfies $\W(n)-1\le M(n)\le\W(n)$, and both values occur: $M(n)=\W(n)$ for $n=2^j+1$ and $n=3\cdot2^j+1$ ($j\ge1$), while $M(11)=15=\W(11)-1$. Our constructive proof packs regular prefix subdigraphs into a strict half-digraph via a two-pass vertex scan, yielding deterministic output-optimal $O(n^2)$-time constructions both for $K_n$ at even orders and for constant-zero-diagonal Latin squares attaining the maximum number $n-1-D(n)$ of nonzero symbols preserving a nonempty proper initial segment at every order $n\ge1$. Finally, a periodic Takagi refinement determines the exact $K_{r+1}$-free maximum $(2-2/r)n-D(r)$ whenever $r\ge2$, $n$ is even, and $r\mid2n$, as well as the exact span $2(r-1)a-D(r)$ of every interval-colorable balanced complete $r$-partite graph $K_{a,\ldots,a}$.
\end{abstract}
\end{frontmatter}

\section{Introduction}
An \emph{interval $w$-coloring} of a finite simple graph $G$ is a proper edge-coloring that uses each color in $\{1,\ldots,w\}$ at least once and assigns a contiguous integer interval of colors to the edges incident with every nonisolated vertex. If such a coloring exists, $G$ is \emph{interval-colorable} and $W(G)$ denotes the largest $w$ for which $G$ admits an interval $w$-coloring. Throughout, graphs are finite, simple, and have at least one edge (isolated vertices impose no constraint and are permitted). For $n\ge2$, let
\[
 M(n)=\max_{|V(G)|=n}W(G)
\]
denote the maximum of $W(G)$ over all $n$-vertex interval-colorable graphs.

Interval edge-colorings were introduced by Asratian and Kamalian \cite{AsK87,AsK94} in connection with open-shop scheduling without waiting. Kamalian \cite{Kam} proved $W(G)\le 2n-3$ for connected graphs, and Giaro, Kubale, and Ma{\l}afiejski \cite{GKM} improved this in 2001 to $W(G)\le 2n-4$ for $n\ge3$; both bounds extend immediately to disconnected graphs. Since 2001, $2n-4$ has remained the sharpest upper bound in terms of $n$ alone. Further improvements have required structural hypotheses such as regularity with $n\ge2\Delta(G)+2$ ($W(G)\le2n-5$, Kamalian and Petrosyan \cite{KaP12}), planarity ($W(G)\le 3n/2-2$, Axenovich et al.\ \cite{AGH24} and Hambardzumyan and Muradyan \cite{HM}), or edge-density bounds \cite{HM}, while Petrosyan \cite{Petrosyan} showed that the leading coefficient $2$ cannot be reduced.

For a regular graph of positive degree, reducing an interval coloring modulo its degree gives a $1$-factorization, and conversely assigning consecutive colors to the factors of a $1$-factorization gives an interval coloring; in particular, $K_{2g}$ is interval-colorable for every $g\ge1$. Determining $W(K_{2g})$ was posed in 1990 (see \cite{KP}). Khachatrian and Petrosyan \cite{KP} established
\[
 \floor{7g/2}-3\le W(K_{2g})\le4g-7\qquad(g\ge9)
\]
and computed $W(K_{2g})$ for $g\le12$ and $g=16$, leaving a gap of order $g/2$ when $g$ is prime. Two earlier conjectures of Petrosyan---$W(K_{2g})=4g-2-p-k$ for $g=p2^k$ with $p$ odd \cite{Petrosyan}, and $W(K_{2g})=4g-2-\floor{\log_2g}-s_2(g)$ where $s_2(g)$ is the binary digit sum (Cycles and Colorings 2012; see \cite{KP})---were disproved, respectively, by Khachatrian in 2012 (see \cite{KP}) and by Khachatrian and Petrosyan \cite{KP}.

In this paper we resolve the complete-graph problem and prove that the same threshold governs arbitrary simple graphs. Define the Takagi function \cite{Takagi,AK}, the integer deficit $D(n)$, and the bound $\W(n)$ by
\begin{gather*}
 \T(x)=\sum_{j=0}^{\infty}2^{-j}\dist(2^jx,\mathbb Z),\\
 D(n)=\ceil{n\T(1/n)},\qquad \W(n)=2n-2-D(n).
\end{gather*}
The function $\T$ is continuous, $1$-periodic, symmetric about $1/2$, and satisfies $\T(z)=\dist(z,\mathbb Z)+\tfrac12\T(2z)$. In extremal combinatorics, $\T$ also governs hypercube edge-isoperimetry \cite{Hart}, minimum hypergraph shadows \cite{FMRT}, and Cayley edge-isoperimetric bounds \cite{Lev}.

\begin{theorem}[Universal bound]\label{thm:universal}
For every interval-colorable simple graph $G$ on $n\ge2$ vertices with at least one edge,
\[
 W(G)\le\W(n)=2n-2-q-\mathbf1_{\{3\cdot2^{q-2}<n<2^q\}},
 \qquad q=\ceil{\log_2 n}.
\]
\end{theorem}
Thus $2n-2-W(G)\ge D(n)=\log_2 n+O(1)$, improving $2n-4$ by $D(n)-2\to\infty$.

\begin{theorem}[Extremal span]\label{thm:extremal}
For every even $n=2g\ge2$,
\[
 M(n)=W(K_n)=\W(n)=4g-3-\ceil{g\T(1/g)}.
\]
For every odd $n\ge3$,
\[
 \W(n)-1\le M(n)\le\W(n),
\]
with $M(n)=\W(n)$ whenever $n=2^j+1$ or $n=3\cdot2^j+1$ for some $j\ge1$.
\end{theorem}

Theorem~\ref{thm:extremal} recovers all values in \cite[Table~2]{KP}, improves $4g-7$ already at $g\in\{13,14,15\}$ (where $D(g)=5$ gives $W(K_{2g})=4g-8$), and confirms the optimality of Petrosyan's power-of-two construction \cite{Petrosyan}. At $n=2^q$ ($q\ge1$), $\W(n)=2n-2-q$ and $K_n$ is the unique extremizer; moreover, every optimal coloring of $K_{2^q}$ has color multiplicity $1+v_2(x)$ at event coordinate $x$ (Corollary~\ref{cor:dyadicunique}). Combined with Theorem~\ref{thm:universal} at order $2n$, our directed construction also shows that at most $n-1-D(n)$ nonzero symbols of a constant-zero-diagonal Latin square of order $n$ can preserve a nonempty proper initial segment, with equality at \emph{every} order $n\ge1$ (Corollary~\ref{cor:latin}), and yields deterministic $O(n^2)$-time constructions for both $K_{2g}$ and extremal Latin squares (Theorem~\ref{thm:algorithm}). At odd orders, the one-color sandwich is genuine: Proposition~\ref{prop:eleven} proves $M(11)=15=\W(11)-1$.

Our potential method extends further to clique-restricted graphs. Writing $M_r(n)$ ($r\ge2$) for the maximum of $W(G)$ over $n$-vertex interval-colorable $K_{r+1}$-free graphs, Theorem~\ref{thm:turan} establishes a periodic Takagi upper bound for all $r,n\ge2$, attained whenever $n$ is even and $r\mid2n$:
\[
 M_r(n)=(2-2/r)n-D(r)\qquad(n\text{ even},\ r\mid2n),
\]
while Corollary~\ref{cor:K4free} determines $M_3(n)=\floor{(4n-6)/3}$ for all $n\ge3$. For balanced complete $r$-partite graphs $K_{a,\ldots,a}$, which are interval-colorable if and only if $ra$ is even (Kamalian and Petrosyan \cite[Corollary~1]{KaP06}; see also \cite{PetBal}), Corollary~\ref{cor:multipartite} answers Problem~3 of \cite{PetBal} by determining the exact maximum span
\[
 W(K_{a,\ldots,a})=2(r-1)a-D(r)\qquad(ra\text{ even}),
\]
recovering \cite[Theorem~2.2.6]{MurThesis} at $r=3$, establishing $W(K_{a,a,a,a})=6a-2$ for all $a\ge1$ at $r=4$---attaining Muradyan's upper bound $2(r-1)a-2$ \cite[Theorem~2.1.4]{MurThesis} (which improved $2(r-1)a-1$ of \cite[Theorem~4]{Mur22}) beyond the cases $a\in\{2,3,4\}$ of \cite[Table~1]{SLWWZ20}---and improving $2(r-1)a-2$ by $D(r)-2$ for all $r\ge5$.

\paragraph{Proof ideas and organization}
In Sections~\ref{sec:event} and~\ref{sec:potential}, we interleave vertex entry and exit events to form nested entry and exit sets $A_x,B_x$ and active sets $S_x=A_x\setminus B_x$ of size $2b_x$ ($0\le x\le n$). Counting matching edges induced on $S_x$ gives a triangular capacity inequality (Lemma~\ref{lem:tent}), which translates into the discrete second-difference bound $\Delta_{b_x}U(x)\ge2b_x^2-e_x\ge b_x$ for a normalized deficit potential $U$ (Lemma~\ref{lem:pot}). A self-contained parabolic expansion of $\T$ yields a quantitative Boros identity (Lemma~\ref{lem:boros}), and a discrete minimum principle gives $U(x)\ge\tfrac n2\T(x/n)$ pointwise (Theorem~\ref{thm:pointwise}) and Theorem~\ref{thm:universal}.

For the matching lower bounds, Section~\ref{sec:equivalence} recalls the reduction $W(K_{2g})=2g-1+R(g)$ to split $1$-factors and two-way detachment from the pair-contracted multigraph $\mathcal G_g$. Section~\ref{sec:profile} defines two reflected dyadic cut profiles for odd $g\ge7$ by rounding a piecewise-linear hypercube potential. In Section~\ref{sec:packing}, we realize each profile directly at the vertex level as arc-disjoint regular prefix subdigraphs inside the strict lower half-digraph $\vec G_L^\circ$, using two capacity-$1$ directional pools and a single-bit pre-pay indicator. In Section~\ref{sec:lift}, gluing reflected halves, directed doubling, and base reflection $2$-factors close a four-term sandwich linking $R_{\mathrm L}(g)$, $2$-factor packings in $2K_g$, and $W(K_{2g})$, simultaneously proving the Latin-square and complete-graph theorems (completed in Section~\ref{sec:mainproof} alongside dyadic uniqueness). Section~\ref{sec:algorithm} gives the $O(n^2)$-time stack implementation, Section~\ref{sec:turan} develops the periodic Takagi--parabola comparison and blow-up/layering constructions for $K_{r+1}$-free and multipartite graphs, and Section~\ref{sec:degree} proves a window degree inequality that rules out span $16$ at order $11$.

\section{Event coordinates and triangular capacities}\label{sec:event}
Fix an interval $w$-coloring of $G$ on $n\ge2$ vertices, and let $V_0\subseteq V(G)$ be its set of nonisolated vertices ($|V_0|\ge2$). Write the color interval at $v\in V_0$ as $[s_v,e_v]\cap\mathbb Z$. For each color $t\in\{1,\ldots,w\}$, define the entered, exited, and active vertex sets
\[
 A(t)=\{v\in V_0:s_v\le t\},\quad B(t)=\{v\in V_0:e_v<t\},\quad S(t)=A(t)\setminus B(t).
\]
Because color class $t$ is a nonempty matching with vertex set $S(t)$, $|S(t)|$ is even and at least $2$. Moreover, $B(t)\subseteq A(t)$, and both $A(t)$ and $B(t)$ grow monotonically with $t$. Define the integer event coordinate and half-width
\[
 x(t)=\tfrac12(|A(t)|+|B(t)|),\qquad b(t)=\tfrac12(|A(t)|-|B(t)|),
\]
so $1\le x(t)<|V_0|\le n$ and $1\le b(t)\le\min(x(t),|V_0|-x(t))$. Monotonicity of $A(t)$ and $B(t)$ implies that all colors with a given coordinate $x(t)=x$ share the same sets $(A(t),B(t))$ and form a contiguous color interval. Let $\lambda_x$ count the colors with coordinate $x$ ($\lambda_0=\lambda_n=0$), so $\sum_{x=1}^{n-1}\lambda_x=w$.

\begin{lemma}[Refined event path]\label{lem:refine}
There exist nested subsets $A_x,B_x\subseteq V(G)$ for $0\le x\le n$ with $B_x\subseteq A_x$, $A_0=B_0=\varnothing$, $A_n=B_n=V(G)$, and integers $b_x$ satisfying
\[
 |A_x|=x+b_x,\quad |B_x|=x-b_x,\quad 0\le b_x\le\min(x,n-x)\quad(0\le x\le n),
\]
such that $b_0=b_n=0$, $|b_{x+1}-b_x|\le1$ ($0\le x<n$), $(A_x,B_x)=(A(t),B(t))$ at every used coordinate $x=x(t)$, $\lambda_x=0$ whenever $b_x=0$, and $b_x\ge1$ on $1\le x<n$ if $G$ has no isolated vertices.
\end{lemma}
\begin{proof}
Order the $2|V_0|$ real events chronologically---placing entries $\{v\in V_0:s_v=1\}$ before color~$1$, entries $\{s_v=t\}$ before exits $\{e_v=t-1\}$ between colors $t-1$ and~$t$ ($2\le t\le w$), and exits $\{e_v=w\}$ after color~$w$---and append a consecutive dummy entry--exit pair for each isolated vertex in $V(G)\setminus V_0$. For $0\le x\le n$, let $A_x$ and $B_x$ be the sets of entered and exited vertices after the first $2x$ events. Since every vertex enters before it exits, $B_x\subseteq A_x$ and $|A_x|+|B_x|=2x$. Putting $b_x=x-|B_x|$ gives $|A_x|=x+b_x$ and $b_x=\tfrac12|A_x\setminus B_x|\in\mathbb Z_{\ge0}$, with $0\le b_x\le\min(x,n-x)$, $b_0=b_n=0$, and $|b_{x+1}-b_x|\le1$ because $|B_{x+1}|-|B_x|\in\{0,1,2\}$.

Before color~$t$, exactly the $|A(t)|+|B(t)|=2x(t)$ events with $s_v\le t$ or $e_v<t$ have occurred, so $(A_{x(t)},B_{x(t)})=(A(t),B(t))$ and $b_{x(t)}=\tfrac12|S(t)|\ge1$. Across each transition $[x(t-1),x(t)]$, all entries precede all exits, so $b_x$ first increases or stays flat and then decreases, remaining at least $\min(b(t-1),b(t))\ge1$. Likewise, $B(1)=\varnothing$ gives $b_x=x$ on $[0,x(1)]$ and $A(w)=V_0$ gives $b_x=|V_0|-x$ on $[x(w),|V_0|]$. Thus $b_x\ge1$ for all $1\le x<|V_0|$, while for $|V_0|\le x\le n$ all real vertices have exited and each dummy pair enters and immediately exits, giving $b_x=0$ and $\lambda_x=0$.
\end{proof}
Write $S_x=A_x\setminus B_x$ ($|S_x|=2b_x$) and $e_x=|E(G[S_x])|$ for $1\le x<n$.

\begin{lemma}[Triangular capacity]\label{lem:tent}
At every coordinate $1\le x<n$,
\begin{equation}\label{eq:tent}
 \sum_{y=1}^{n-1}\lambda_y\pos{b_x-|x-y|}
 \le e_x\le b_x(2b_x-1).
\end{equation}
\end{lemma}
\begin{proof}
If $b_x=0$ all three expressions vanish. Suppose $b_x\ge1$ and fix $y$ with $\lambda_y>0$. Because $(A_z)$ and $(B_z)$ both grow monotonically, $|A_x|-|A_y|$ and $|B_x|-|B_y|$ have the same sign, so
\[
 |S_x\triangle S_y|\le\big||A_x|-|A_y|\big|+\big||B_x|-|B_y|\big|=\big|(|A_x|+|B_x|)-(|A_y|+|B_y|)\big|=2|x-y|.
\]
In the matching $M$ of any color at coordinate $y$ (whose vertex set is $S_y$), at most $|S_y\setminus S_x|$ vertices of $S_y\cap S_x$ are matched outside $S_x$. Since $|S_y\cap S_x|-|S_y\setminus S_x|=|S_x|-|S_x\triangle S_y|\ge2(b_x-|x-y|)$, $M$ contributes at least $\pos{b_x-|x-y|}$ edges inside $S_x$. Summing over the pairwise edge-disjoint color matchings of the simple graph $G$ yields \eqref{eq:tent}, since $e_x\le\binom{2b_x}{2}=b_x(2b_x-1)$.
\end{proof}

\section{Discrete potentials and the universal bound}\label{sec:potential}
Set $\delta_x=2-\lambda_x$ for $1\le x<n$ and define the integer function
\begin{equation}\label{eq:eventC}
 C(x)=\sum_{y=1}^{n-1}\delta_y\pos{x-y},\quad
 H=C(n),\quad d=\sum_{y=1}^{n-1}\delta_y=2n-2-w,
\end{equation}
so $C(0)=C(1)=0$ and $C(n)-C(n-1)=d$. For any function $f$ and step $b$, put $\Delta_b f(x)=2f(x)-f(x-b)-f(x+b)$, and call an integer step $b$ \emph{admissible} at $x\in\{1,\ldots,n-1\}$ if $0\le b\le\min(x,n-x)$. The normalized potential
\[
 U(x)=\frac{x}{n}H-C(x)
\]
satisfies $U(0)=U(n)=0$, $\Delta_1 U(x)=\delta_x$ ($1\le x<n$), and $U(1)+U(n-1)=d$.

\begin{lemma}[Potential form]\label{lem:pot}
For every $1\le x<n$,
\begin{equation}\label{eq:jump}
 \Delta_{b_x}U(x)\ge 2b_x^2-e_x\ge b_x\quad(b_x\ge1),
 \qquad \Delta_1 U(x)=2\quad(b_x=0).
\end{equation}
\end{lemma}
\begin{proof}
For $b\ge0$ and $u\in\mathbb R$, the piecewise-linear identity $\pos{u-b}+\pos{u+b}-2\pos{u}=\pos{b-|u|}$ is immediate for $u\ge0$ and extends to $u<0$ because $\pos{u}-\pos{-u}=u$ makes both sides even in $u$. For any admissible integer step $b$ at $x$, the linear term $\tfrac{x}{n}H$ cancels under $\Delta_b$, so \eqref{eq:eventC} with $u=x-y$ gives
\[
 \Delta_b U(x)=C(x-b)+C(x+b)-2C(x)=\sum_{y=1}^{n-1}\delta_y\pos{b-|x-y|}.
\]
When $b=b_x\ge1$, admissibility $b_x\le\min(x,n-x)$ keeps every $y$ with $|x-y|<b_x$ inside $\{1,\ldots,n-1\}$, so $\sum_{y=1}^{n-1}\pos{b_x-|x-y|}=b_x+2\sum_{i=1}^{b_x-1}(b_x-i)=b_x^2$. Substituting $\delta_y=2-\lambda_y$ and Lemma~\ref{lem:tent} gives $\Delta_{b_x}U(x)\ge2b_x^2-e_x\ge b_x$. When $b_x=0$, Lemma~\ref{lem:refine} gives $\lambda_x=0$ and hence $\Delta_1U(x)=\delta_x=2$.
\end{proof}

\begin{lemma}[Quantitative Boros identity]\label{lem:boros}
Let $\phi(t)=\dist(t,\mathbb Z)$ and $P(t)=\{t\}(1-\{t\})=\phi(t)(1-\phi(t))$, where $\{t\}=t-\floor{t}$. For all $x,h\in\mathbb R$, put $a_m=\phi(2^mx)$ and $h_m=\phi(2^mh)$ ($m\ge0$). Then
\begin{equation}\label{eq:qboros}
\begin{aligned}
 E(x,h):={}&\T(x-h)+\T(x+h)+2h_0-2\T(x)\\
 ={}&2\pos{h_0-a_0}+2\sum_{m=0}^{\infty}2^{-m}\pos{h_m-a_m}.
\end{aligned}
\end{equation}
In particular, $h_0=h$ when $h\in[0,1/2]$, and $E(x,h)\ge0$ with equality if and only if $h_m\le a_m$ for all $m\ge0$.
\end{lemma}
\begin{proof}
On $[0,1/2]$ we have $P(t)=t-t^2$ and $\tfrac12P(2t)=t-2t^2$, so $P(t)-\tfrac12P(2t)=\phi(t)^2$, which extends to $\mathbb R$ by evenness and $1$-periodicity. Because $0\le P\le\tfrac14$, summing $2^{-m}\bigl(P(2^mt)-\tfrac12P(2^{m+1}t)\bigr)$ over $m\ge0$ telescopes to $P(t)$. Substituting $\phi(u)=P(u)+\phi(u)^2$ into the definition of $\T$ then yields
\begin{equation}\label{eq:parabola}
 \sum_{m=0}^{\infty}2^{-m}\phi(2^mt)^2=P(t),\qquad
 \T(t)=P(t)+\sum_{m=0}^{\infty}2^{-m}P(2^mt).
\end{equation}

We next check that $\Delta_sP(t)=2\phi(s)^2-2\pos{\phi(s)-\phi(t)}$ for all $t,s\in\mathbb R$. By evenness and $1$-periodicity of $P$, both sides are unchanged under $t\mapsto\pm t+k$ and $s\mapsto\pm s+\ell$ ($k,\ell\in\mathbb Z$), so we may assume $t,s\in[0,1/2]$. Put $Q(u)=u(1-u)$, which agrees with $P$ on $[0,1]$. Then $t,t+s,|t-s|\in[0,1]$ and $\Delta_sQ(t)=2s^2$, while $Q(u)-Q(-u)=2u$ gives $P(t-s)=Q(|t-s|)=Q(t-s)+2\pos{s-t}$, whence $\Delta_sP(t)=\Delta_sQ(t)-2\pos{s-t}=2s^2-2\pos{s-t}$.

Applying $\Delta_h$ termwise to the uniformly convergent series \eqref{eq:parabola}, with $\Delta_h(P\circ 2^m)(x)=(\Delta_{2^mh}P)(2^mx)=2h_m^2-2\pos{h_m-a_m}$, gives
\[
 \Delta_h\T(x)=2\Bigl(h_0^2+\sum_{m=0}^{\infty}2^{-m}h_m^2\Bigr)-2\pos{h_0-a_0}-2\sum_{m=0}^{\infty}2^{-m}\pos{h_m-a_m}.
\]
By \eqref{eq:parabola} at $t=h$, the bracketed sum equals $h_0^2+P(h)=h_0^2+h_0(1-h_0)=h_0$, proving \eqref{eq:qboros}.
\end{proof}
Setting $x=(u+v)/2$ and $h=|u-v|/2$ in Lemma~\ref{lem:boros} recovers Boros's inequality \cite[Corollary~3.3]{Boros},
\begin{equation}\label{eq:boros}
 2\T((u+v)/2)\le\T(u)+\T(v)+|u-v|\qquad(u,v\in[0,1]).
\end{equation}
For $V_n(x)=\tfrac n2\T(x/n)$, \eqref{eq:boros} gives
\begin{equation}\label{eq:sub}
 \Delta_b V_n(x)\le b
\end{equation}
for every admissible integer step $b$ at $x\in\{1,\ldots,n-1\}$.

\begin{lemma}[Comparison principle]\label{lem:compare}
Let $J=[a,c]\cap\mathbb Z$ and let $s_x\ge1$ be an integer for each $a<x<c$ with $x\pm s_x\in J$. If $f,g\colon J\to\mathbb R$ satisfy $f\ge g$ at $a$ and $c$, and $\Delta_{s_x}f(x)\ge\Delta_{s_x}g(x)$ for every $a<x<c$, then $f\ge g$ on $J$.
\end{lemma}
\begin{proof}
If $f-g$ attains a negative minimum on $J$, let $x$ be its smallest minimizer. Then $a<x<c$, and $\Delta_{s_x}(f-g)(x)\ge0$ forces $x-s_x$ to attain the same minimum, contradicting the minimality of $x$.
\end{proof}

\begin{theorem}[Pointwise Takagi bound]\label{thm:pointwise}
For the potential of any interval coloring,
\[
 U(x)\ge\frac n2\T(x/n)\qquad(x\in\{0,\ldots,n\}).
\]
\end{theorem}
\begin{proof}
Both $U$ and $V_n$ vanish at $0$ and $n$. Apply Lemma~\ref{lem:compare} with steps $s_x=\max(b_x,1)$, using \eqref{eq:jump} and \eqref{eq:sub} (when $b_x=0$, $\Delta_1V_n(x)\le1<2=\Delta_1U(x)$).
\end{proof}
By symmetry of $\T$, $d=U(1)+U(n-1)\ge n\T(1/n)$, and integrality of $d$ gives $w\le2n-2-D(n)$.

\begin{remark}[Sharpness of the triangular relaxation]\label{rem:relax}
Theorem~\ref{thm:pointwise} is exact for the real triangular relaxation: taking full steps $b_x=\min(x,n-x)$, $U=V_n$, and $\lambda_x=2-\Delta_1V_n(x)\ge1$ (by \eqref{eq:sub} at $b=1$), the functional equation gives $\Delta_x V_n(x)=n[\T(x/n)-\tfrac12\T(2x/n)]=x=b_x$ for $x\le n/2$ (and symmetrically for $x>n/2$). The outer inequality of \eqref{eq:tent} then holds with equality for every $1\le x<n$, and $\sum_{x=1}^{n-1}\lambda_x=2n-2-n\T(1/n)$. Thus any sharpening of $\W(n)$ at odd orders must use integrality or constraints beyond \eqref{eq:tent}, such as Theorem~\ref{thm:window}.
\end{remark}

\begin{lemma}[Ceiling evaluation]\label{lem:ceiling}
For every integer $n\ge1$, with $q=\ceil{\log_2n}$,
\[
 D(n)=q+\mathbf1_{\{3\cdot2^{q-2}<n<2^q\}}.
\]
In particular, $D(1)=0$, $D(2n)=D(n)+1$, and for $n\ge2$, $D(n)-D(n-1)\in\{-1,0,1\}$, with $D(n)-D(n-1)\in\{0,1\}$ for odd $n$.
\end{lemma}
\begin{proof}
Put $\beta(x)=\phi(x)+\tfrac12\phi(2x)$. On $[0,1]$, $\beta(x)$ equals $2x$ on $[0,1/4]$, $1/2$ on $[1/4,3/4]$, and $2(1-x)$ on $[3/4,1]$, so $\beta\le1/2$ and $\T(x)=\sum_{j\ge0}4^{-j}\beta(4^jx)\le2/3$.

If $n=2^k$, the first $k$ terms of $n\T(1/n)$ equal $1$ and the tail vanishes, giving $n\T(1/n)=k=D(n)$. Otherwise $2^k<n<2^{k+1}$ ($q=k+1$); put $z=2^k/n\in(1/2,1)$, so $n\T(1/n)=k+\T(z)/z$. When $n\le3\cdot2^{k-1}$, we have $z\ge2/3$, hence $0<\T(z)\le2/3\le z$ and $D(n)=k+1=q$. When $3\cdot2^{k-1}<n<2^{k+1}$, we have $z\in(1/2,2/3)$, and $u:=2z-1=(2^{k+1}-n)/n\in(0,1/3)$ is nondyadic because the reduced denominator of $z$ has an odd factor exceeding~$1$. Since $\T(z)=1-z+\tfrac12\T(u)$, we have $\T(z)>z$ if and only if $\T(u)>2u$. For nondyadic $u\in(0,1/4]$, $\beta(u)=2u$ and $\T(4u)>0$ give $\T(u)=2u+\tfrac14\T(4u)>2u$; for $u\in(1/4,1/3)$, $\beta(u)=1/2$ gives
\[
 \T(u)-2u=\tfrac14\bigl[\T(4u-1)-2(4u-1)\bigr].
\]
Because $u\mapsto4u-1$ multiplies $1/3-u$ by $4$ and preserves nondyadicity, its iterates enter $(0,1/4]$, yielding $\T(u)>2u$. Together with $\T(z)\le2/3$ and $z>1/2$, this gives $1<\T(z)/z<4/3<2$ and hence $D(n)=k+2=q+1$. The scaling and first-difference claims follow directly.
\end{proof}
\begin{proof}[Proof of Theorem~\ref{thm:universal}]
Combine Theorem~\ref{thm:pointwise} (via $w\le2n-2-D(n)$) with Lemma~\ref{lem:ceiling}.
\end{proof}

\begin{remark}[Bounded edge multiplicity]
For a loopless interval-colorable multigraph $G$ on $n\ge2$ vertices with at least one edge and maximum edge multiplicity $\mu$, counting parallel edges gives $e_x\le\mu b_x(2b_x-1)$ in Lemma~\ref{lem:tent}. Setting $\delta_x=2\mu-\lambda_x$ in \eqref{eq:eventC} yields $\Delta_{b_x}U(x)\ge\mu b_x$ ($b_x\ge1$) and $\Delta_1U(x)=2\mu$ ($b_x=0$); comparing with $\mu V_n$ gives $W(G)\le\floor{\mu(2n-2-n\T(1/n))}$.
\end{remark}

\section{Reduction to split matchings and 2-factor packings}\label{sec:equivalence}
Partition $V(K_{2g})$ into $g$ ordered vertex pairs $P_0,\ldots,P_{g-1}$. A perfect matching of $K_{2g}$ is \emph{split at cut $a$} ($1\le a<g$) if no edge joins $\bigcup_{i<a}P_i$ to its complement, and is \emph{split} if it is split at some $a\in\{1,\ldots,g-1\}$ (choosing one assigned cut if several exist). Let $R(g)$ denote the maximum number of split factors in a $1$-factorization of $K_{2g}$. We include the short proof of the equivalence from Khachatrian and Petrosyan \cite[Theorem~7]{KP}, as its explicit color assignment is used in Section~\ref{sec:algorithm}.

\begin{lemma}[Split-matching equivalence]\label{lem:split}
For every $g\ge1$, $W(K_{2g})=2g-1+R(g)$.
\end{lemma}
\begin{proof}
For $g=1$ there are no cuts and $W(K_2)=1=2g-1+R(1)$; assume $g\ge2$ and put $n=2g$. In any interval $w$-coloring of $K_n$, every vertex $v$ has spectrum $[s_v,s_v+n-2]$, with extreme starts $1$ and $w-n+2$. Because two vertices attaining these extremes are adjacent, their spectra intersect, so $r:=w-n+1$ satisfies $0\le r\le n-2$. For $1\le t\le r$, color $t$ covers $A_t=\{v:s_v\le t\}$ and color $t+n-1$ covers $V(K_n)\setminus A_t$; both sets are nonempty and even, so colors $t$ and $t+n-1$ form a $1$-factor split by $A_t$. Since $A_1\subseteq\cdots\subseteq A_r$, relabeling vertices into pairs $P_0,\ldots,P_{g-1}$ turns each $A_t$ into a pair-prefix, and colors $r+1,\ldots,n-1$ provide the remaining $1$-factors, giving $R(g)\ge r$.

Conversely, given a $1$-factorization of $K_n$ with $r$ split factors ordered by nondecreasing cuts $1\le a_1\le\cdots\le a_r<g$ (note $r\le n-2$, as edges between $P_0$ and $P_{g-1}$ are never split), assign color $t$ to the prefix half and $t+n-1$ to the suffix half of the $t$th split factor ($1\le t\le r$), and assign $r+1,\ldots,n-1$ to the remaining $n-1-r$ factors. A vertex on the suffix side of $k$ split factors---necessarily the first $k$---receives spectrum $[k+1,k+n-1]$, and every color in $\{1,\ldots,n-1+r\}$ occurs because both sides of each cut are nonempty. Thus $W(K_{2g})\ge n-1+R(g)$.
\end{proof}

Contracting each pair $P_i$ to a single vertex $i\in\{0,\ldots,g-1\}$ turns $K_{2g}$ into the multigraph $\mathcal G_g$ with four parallel edges between any two distinct vertices and one loop (contributing degree~$2$) at each vertex.

\begin{lemma}[Two-way detachment]\label{lem:detach}
Any family of edge-disjoint spanning $2$-regular subgraphs of $\mathcal G_g$ extends to a $2$-factorization of $\mathcal G_g$ and detaches into a $1$-factorization of $K_{2g}$ preserving all assigned prefix cuts.
\end{lemma}
\begin{proof}
Deleting the given $2$-factors leaves a $2d$-regular residual multigraph ($d\ge0$). Orienting its Euler circuits gives indegree and outdegree $d$ at every vertex (loops contribute $1$ to each), so the corresponding out--in bipartite multigraph is $d$-regular and decomposes into $d$ perfect matchings by Hall's theorem \cite{Hall35}, completing a $2$-factorization of $\mathcal G_g$ into $2g-1$ colored $2$-factors.

Now detach $0,\ldots,g-1$ into pairs $P_0,\ldots,P_{g-1}$ sequentially. At an unsplit vertex $v$, form the auxiliary bipartite multigraph between the $2g-1$ factor colors and the current neighbors of $v$ (treating the loop at $v$ as a distinct neighbor), with one edge per half-edge incident to $v$. Every color vertex has degree $2$, while each neighbor vertex has degree $4$ if still unsplit and degree $2$ if already split or representing the loop at $v$. Alternating labels $0,1$ along the even-length Euler circuits of this even-degree bipartite multigraph and routing half-edges at $v$ to the two vertices of $P_v$ accordingly gives each vertex of $P_v$ degree $1$ in every factor color, separates the two ends of the loop at $v$ across $P_v$, and halves the multiplicity to every neighbor ($2$ to unsplit vertices, $1$ to split vertices). Detaching all $g$ vertices yields $K_{2g}$ and a $1$-factorization preserving every prefix cut.
\end{proof}

\begin{corollary}\label{cor:packing}
The maximum number of edge-disjoint split perfect matchings in $K_{2g}$ (without requiring completion to a $1$-factorization) equals $R(g)$, and coincides with the maximum number of edge-disjoint split spanning $2$-factors in $\mathcal G_g$.
\end{corollary}
\begin{proof}
Pair contraction maps edge-disjoint split perfect matchings in $K_{2g}$ to edge-disjoint split spanning $2$-factors in $\mathcal G_g$, and Lemma~\ref{lem:detach} lifts any such family back to a $1$-factorization of $K_{2g}$.
\end{proof}

\section{The dyadic cut profile}\label{sec:profile}
From here through Section~\ref{sec:lift} we work on $g$ ordered indices $[0,g)=\{0,\ldots,g-1\}$, treating odd $g\ge7$ first (the small odd orders $g\in\{1,3,5\}$ are handled directly in Section~\ref{sec:lift}). Fix an odd integer $g\ge7$ and set
\[
 q=\ceil{\log_2g},\qquad T=2^{q-2},\qquad m_0=\frac{g-1}{2},\qquad D=D(g)=q+\mathbf1_{\{g>3T\}},
\]
so $2T<g<4T$ and $T\le m_0<2T$. Define the continuous piecewise-linear convex potential $\Lpot\colon[0,\infty)\to[0,\infty)$ by
\begin{equation}\label{eq:L}
 \Lpot(x)=0\quad(0\le x\le1),\qquad
 \Lpot(x)=\frac{k+1}{2}x-2^{k-1}\quad(2^{k-1}\le x\le2^k,\ k\ge1),
\end{equation}
which interpolates the hypercube induced-edge counts $\Lpot(2^k)=k2^{k-1}$ of Hart's formula \cite{Hart,Lev}. For $\tau\in\{\tau_-,\tau_+\}$ with $\tau_-=\floor{gD/2}$ and $\tau_+=\ceil{gD/2}$, define
\begin{align}
 H_\tau(x)&=\max\{\Lpot(x),\,Dx-\tau+\Lpot(g-x)\}\qquad(0\le x\le g),\label{eq:H}\\
 Q_\tau(i)&=\floor{H_\tau(i)}\quad(0\le i\le g),\qquad \ell_i=Q_\tau(i)-Q_\tau(i-1)\quad(1\le i\le g),\label{eq:ell}\\
 r_i&=1+\ell_i-\ell_{i+1}\qquad(1\le i<g),\label{eq:r}
\end{align}
suppressing the superscript $\tau$ when $\tau$ is fixed. A cut $c\in\{1,\ldots,g-1\}$ with $r_c>0$ is called \emph{active}.

\begin{theorem}[Dyadic cut profile]\label{thm:profile}
For both $\tau\in\{\tau_-,\tau_+\}$, the profile \eqref{eq:ell}--\eqref{eq:r} satisfies:
\begin{enumerate}
\item[\textup{(P1)}] $\ell_1=0$ and $\ell_g=D$.
\item[\textup{(P2)}] $r_i\in\{0,1,2\}$ for all $1\le i<g$.
\item[\textup{(P3)}] $(r_1,r_2,r_3)=(r_{g-3},r_{g-2},r_{g-1})=(0,1,0)$.
\item[\textup{(P4)}] Any two consecutive active cuts $i<j$ satisfy $j-i\ge\max(r_i,r_j)$.
\item[\textup{(P5)}] For every $1\le s<m_0$:
 \textup{(a)} $\ell_{2s+1}\ge\ell_{s+2}$, with $r_{2s+1}\le1$ whenever equality holds;
 \textup{(b)} if $r_s>0$ and $r_{2s+1}>0$, then $\ell_{2s+1}\ge\ell_{s+1}+1$.
\end{enumerate}
Moreover, $r_i^{(\tau_-)}=r_{g-i}^{(\tau_+)}$ for $1\le i<g$, and $\sum_{i=1}^{g-1}r_i=g-1-D$.
\end{theorem}

Each property plays a direct role in the vertex scan of Section~\ref{sec:packing}: (P1) fixes the total cut multiplicity $g-1-D$ by telescoping \eqref{eq:r}; (P3) keeps all active cuts $\le g-2$ so no arc reaches the antidiagonal $x+y=g-1$; (P4) prevents earlier closing cuts from exhausting the rightmost eligible vertices; (P4) and (P5)(a) supply two units of slack whenever an even multiplicity-$2$ cut $c=2s$ enters its closing phase (whereas an odd multiplicity-$2$ cut enters via its midpoint step, which establishes invariant (V2) below); and (P5)(a)--(b) isolate the odd midpoints that pre-pay one unit of capacity a stage early.

\subsection{Slopes, reflection, and convex rounding}
Set $a_i=\Lpot(i)-\Lpot(i-1)$ ($i\ge1$) and $\beta_i=H_\tau(i)-H_\tau(i-1)$ ($1\le i\le g$). From \eqref{eq:L},
\begin{equation}\label{eq:a}
 a_1=0,\qquad a_i=\frac{\ceil{\log_2i}+1}{2}\quad(i\ge2),\qquad
 a_{2i-1}=a_{2i}=a_i+\frac12\quad(i\ge2),
\end{equation}
so $(a_i)$ is nondecreasing with $a_2-a_1=1$ and $a_{i+1}-a_i=\tfrac12\mathbf1_{\{i\text{ is a power of }2\}}$ for $i\ge2$.

Put $Z_\tau(x)=\Lpot(x)+\tau-Dx-\Lpot(g-x)$. Wherever differentiable, $Z_\tau'(x)=\Lpot'(x)+\Lpot'(g-x)-D\le0$: when $D=q+1$ both slopes are at most $(q+1)/2$, while when $D=q$ we have $2T+1\le g\le 3T-1$ (as $g\ge7$ is odd), so either both $x$ and $g-x$ lie in $[0,2T]$ (slopes $\le q/2$) or one exceeds $2T$ and the other is below $T$ (slopes $\le(q+1)/2$ and $\le(q-1)/2$). Hence $Z_\tau$ is nonincreasing, so $a_i\le D-a_{g+1-i}$. Because $H_\tau$ is the maximum of two convex functions that are affine on $(i-1,i)$ with slopes $a_i$ and $D-a_{g+1-i}$ and take half-integral values at integers, $H_\tau$ is convex and satisfies
\begin{equation}\label{eq:beta}
 a_i\le\beta_i\le D-a_{g+1-i},\qquad \beta_{i+1}\ge\beta_i,\qquad \beta_i\in\tfrac12\mathbb Z.
\end{equation}
Writing $\tau'=gD-\tau$ (so $\{\tau,\tau'\}=\{\tau_-,\tau_+\}$), \eqref{eq:H} and $Di-\tau\in\mathbb Z$ give the reflection identities
\[
 H_\tau(x)=Dx-\tau+H_{\tau'}(g-x),\qquad Q_\tau(i)=Di-\tau+Q_{\tau'}(g-i),
\]
whose first and second differences yield
\begin{equation}\label{eq:reflectdiff}
 \beta_i^{(\tau)}+\beta_{g+1-i}^{(\tau')}=\ell_i^{(\tau)}+\ell_{g+1-i}^{(\tau')}=D,\qquad r_i^{(\tau)}=r_{g-i}^{(\tau')}.
\end{equation}

We now locate where \eqref{eq:H} switches branches. When $D=q+1$, we have $T<m_0<m_0+1\le2T$ and $\Lpot(m_0+1)-\Lpot(m_0)=q/2$, giving $Z_\tau(m_0)=\tau-gD/2+1/2\ge0$ and $Z_\tau(m_0+1)=\tau-gD/2-1/2\le0$; thus $H_\tau(i)=\Lpot(i)$ for $i\le m_0$ and $\beta_{m_0+1}=(q+1)/2+gD/2-\tau$. When $D=q$, $2T+1\le g\le 3T-1$ puts both $x$ and $g-x$ in $[T,2T]$ for $x\in[T,g-T]$, so $Z_\tau(x)=\tau-gD/2\in\{-1/2,0,1/2\}$ is constant there, while $a_T=(q-1)/2$ and $a_{g+1-T}=q/2$ give $Z_\tau(T-1)=Z_\tau(T)+1/2\ge0$. Consequently, $H_\tau(i)=\Lpot(i)$ for all $i\le m_0$, \emph{except} when $q$ is odd, $D=q$, and $\tau=\tau_-$ (which forces $q\ge5$ and $T\ge8$ since $D(7)=4$), where
\begin{equation}\label{eq:phase}
 H_{\tau_-}(i)=\Lpot(i)\quad(i<T),\qquad H_{\tau_-}(i)=\Lpot(i)+1/2\quad(T\le i\le m_0).
\end{equation}
Hence $\beta_i=a_i$ for all $i\le m_0$ except at $i=T$ in \eqref{eq:phase}, where $\beta_T=q/2=a_T+1/2$; even there, $a_T=(q-1)/2\in\mathbb Z$ and $\Lpot(T)=(q-2)2^{q-3}\in\mathbb Z$ make $\Lpot(T-1)\in\mathbb Z$, so $Q_{\tau_-}(i)=\floor{\Lpot(i)}$ for all $i\le T$ and $\ell_T=a_T$.

\begin{lemma}[Convex rounding]\label{lem:rounding}
Let $(H_i)$ be a convex sequence in $\tfrac12\mathbb Z$ with nondecreasing differences $\beta_i=H_i-H_{i-1}$, and put $\ell_i=\floor{H_i}-\floor{H_{i-1}}$ and $r_i=1+\ell_i-\ell_{i+1}$. Whenever the indices are in range,
\begin{align}
 \floor{\beta_i}\le\ell_i&\le\ceil{\beta_i},\label{eq:round}\\
 r_{i-1}>0&\implies\ell_i\le\beta_i,\label{eq:roundleft}\\
 r_i>0&\implies\ell_i\ge\beta_i,\label{eq:roundright}\\
 r_i=2&\implies\beta_i=\beta_{i+1}=\ell_i-1/2.\label{eq:doublephase}
\end{align}
Consequently, if $\beta_{i+1}-\beta_i\le1/2$, or if $\beta_i,\beta_{i+1}\in\mathbb Z$ with $\beta_{i+1}-\beta_i\le1$, then $|\ell_{i+1}-\ell_i|\le1$.
\end{lemma}
\begin{proof}
Put $\eta_i=H_i-\floor{H_i}\in\{0,1/2\}$, so $\ell_i=\beta_i+\eta_{i-1}-\eta_i$, giving \eqref{eq:round}. If $\ell_i>\beta_i=h+1/2$ ($h\in\mathbb Z$), then $\ell_i=h+1$ and $\eta_{i-1}=1/2$, so $\beta_{i-1}\le\beta_i$ gives $\ell_{i-1}\le\beta_{i-1}+\eta_{i-2}-1/2\le h$ and $r_{i-1}\le0$, proving \eqref{eq:roundleft}. Symmetrically, $\ell_i<\beta_i=h+1/2$ forces $\eta_i=1/2$, $\ell_{i+1}\ge h+1$, and $r_i\le0$, proving \eqref{eq:roundright}. If $r_i=2$, then $\ell_{i+1}=\ell_i-1$, so \eqref{eq:round} gives $\ell_i-1/2\le\beta_i\le\beta_{i+1}\le\ell_{i+1}+1/2=\ell_i-1/2$, proving \eqref{eq:doublephase}. The final assertion follows immediately from \eqref{eq:round}.
\end{proof}

\subsection{Verification of (P1)--(P5)}
\paragraph{Proof of \textup{(P1)}--\textup{(P4)}}
Since $Q_\tau(0)=Q_\tau(1)=0$, we have $\ell_1=0$, and \eqref{eq:reflectdiff} gives $\ell_g=D-\ell_1^{(\tau')}=D$, proving (P1). Next, every adjacent pair $(\beta_i,\beta_{i+1})$ satisfies the final hypothesis of Lemma~\ref{lem:rounding}: for $i<m_0$ (and by \eqref{eq:reflectdiff} for $i>m_0+1$), $\beta_i=a_i$ except at $i=T$ in \eqref{eq:phase}, where $\beta_T=\beta_{T+1}=q/2$ and $\beta_T-\beta_{T-1}=1/2$; across the center, $(\beta_{m_0},\beta_{m_0+1},\beta_{m_0+2})$ equals $(q/2,\,(q+1)/2+gD/2-\tau,\,q/2+1)$ when $D=q+1$ (steps of $1/2$ for odd $q$, integers with step $\le1$ for even $q$), while when $D=q$ ($2T+1\le g\le3T-1$, $T\ge4$), $[m_0,m_0+1]\subseteq[T,g-T]\subseteq[T,2T]$ gives $\beta_{m_0+1}=q/2$, and $T\le m_0<2T$ together with \eqref{eq:reflectdiff} gives $\beta_{m_0}\in\{(q-1)/2,q/2\}$ and $\beta_{m_0+2}=q-\beta_{m_0}^{(\tau')}\in\{q/2,(q+1)/2\}$ (steps $\le1/2$). Hence $|\ell_{i+1}-\ell_i|\le1$ for all $1\le i<g$, proving (P2). For $g\ge9$ we have $m_0\ge4$, and $0,\ldots,4$ lie below $T$ whenever \eqref{eq:phase} applies ($T\ge8$), so $(Q_\tau(0),\ldots,Q_\tau(4))=(0,0,1,2,4)$ and $(r_1,r_2,r_3)=(0,1,0)$; at $g=7$, direct calculation gives $r=(0,1,0,0,1,0)$. Reflection \eqref{eq:reflectdiff} gives $(r_{g-3},r_{g-2},r_{g-1})=(0,1,0)$, proving (P3). Finally, if $r_i=2$, then \eqref{eq:doublephase} gives $\ell_i>\beta_i$ and $\ell_{i+1}<\beta_{i+1}$, so \eqref{eq:roundleft}--\eqref{eq:roundright} force $r_{i-1}=r_{i+1}=0$, proving (P4).

\paragraph{Proof of \textup{(P5)(b)}}
Note first that $\ell_i\le\ceil{a_i}$ for all $i\le m_0$ (by \eqref{eq:round} when $\beta_i=a_i$, and since $\ell_T=a_T$ at $i=T$ in \eqref{eq:phase}). Suppose $1\le s<m_0$ has $r_s>0$ and $r_{2s+1}>0$; by (P3), $s\ge2$. Then \eqref{eq:roundleft} gives $\ell_{s+1}\le a_{s+1}$ (including at $s+1=T$), while \eqref{eq:roundright}, \eqref{eq:beta}, and \eqref{eq:a} yield $\ell_{2s+1}\ge\beta_{2s+1}\ge a_{2s+1}=a_{s+1}+1/2\ge\ell_{s+1}+1/2$, forcing $\ell_{2s+1}\ge\ell_{s+1}+1$.

\paragraph{Proof of \textup{(P5)(a)}}
We first show that for every $3\le t\le m_0$, we have $\beta_{2t-3}\ge\ell_t$ except possibly when $t=T+1$ in \eqref{eq:phase}, in which case $\ell_{2t-3}^{(\tau_-)}\ge\ell_t$ and $\ell_{2t-2}^{(\tau_-)}\ge\ell_t$:
\begin{itemize}
\item If $t-1$ is not a power of~$2$, then $a_{t-1}=a_t$ and \eqref{eq:a} gives $\beta_{2t-3}\ge a_{2t-3}=a_{t-1}+1/2=a_t+1/2\ge\ceil{a_t}\ge\ell_t$.
\item If $t-1$ is a power of~$2$, then $a_{2t-3}=a_t$, $\Lpot(t-1)\in\mathbb Z$, and $t-1\le T$ (as $t\le m_0<2T$). Unless $t-1=T$ in \eqref{eq:phase}, both $t-1$ and $t$ lie in the unshifted region (in \eqref{eq:phase}, $T\ge8$ and $t-1\le T/2$ give $t<T$), so $H_\tau(t-1)=\Lpot(t-1)\in\mathbb Z$ and $\beta_t=a_t$ imply $\ell_t=\floor{a_t}\le a_{2t-3}\le\beta_{2t-3}$.
\item If $t=T+1\le m_0$ in \eqref{eq:phase}, write $q=D=2h+1$ ($h\ge2$), so $\ell_t=h+1$ and $2t-3=2T-1$. In the unshifted twin $\tau_+$, $H_{\tau_+}(i)=\Lpot(i)$ holds for all $i\le T+1$, giving $\ell_j^{(\tau_+)}\le\ceil{a_T}=h$ ($1\le j\le T$) and, since $\Lpot(T)\in\mathbb Z$, $\ell_{T+1}^{(\tau_+)}=\floor{a_{T+1}}=h$. Because $2T+1\le g\le3T-1$, both $g-(2T-1)$ and $g+1-(2T-1)$ lie in $[1,T+1]$, so \eqref{eq:reflectdiff} yields $\ell_{2T-1}^{(\tau_-)}\ge(2h+1)-h=\ell_t$ and $\ell_{2T}^{(\tau_-)}\ge\ell_t$.
\end{itemize}
Now set $t=s+2$ ($1\le s<m_0$). If $t\le m_0$, either $\beta_{2s+1}\ge\ell_t$---whence \eqref{eq:round} gives $\ell_{2s+1}\ge\floor{\beta_{2s+1}}\ge\ell_t$ and \eqref{eq:doublephase} rules out $r_{2s+1}=2$ on equality---or $t=T+1$ in \eqref{eq:phase}, where $\ell_{2s+1},\ell_{2s+2}\ge\ell_t$ gives $r_{2s+1}=1+\ell_{2s+1}-\ell_{2s+2}\le1$ on equality. If $t=m_0+1$ ($2s+1=g-2$), then (P1), (P3), and \eqref{eq:reflectdiff} give $r_{g-2}=1$ and $\ell_{g-2}=D-\ell_3^{(\tau')}=D-1$, whereas $\beta_{m_0+1}\le(D+1)/2$ and $D\ge4$ give $\ell_{m_0+1}\le\ceil{(D+1)/2}\le D-1=\ell_{g-2}$. Telescoping \eqref{eq:r} with (P1) gives $\sum_{i=1}^{g-1}r_i=g-1-D$, completing the proof of Theorem~\ref{thm:profile}.

\section{The directed one-sided construction}\label{sec:packing}
Let $\vec G_L^\circ$ be the loopless simple digraph on $[0,g)=\{0,1,\ldots,g-1\}$ with arc set
\[
 A(\vec G_L^\circ)=\{(x,y)\in[0,g)^2:x\ne y\text{ and }x+y<g-1\}.
\]

\begin{theorem}[Directed one-sided construction]\label{thm:onesided}
Let $g\ge7$ be odd and let $r=(r_1,\ldots,r_{g-1})$ be either profile from Theorem~\ref{thm:profile}. For each active cut $c$, there exists a loopless simple digraph $\vec L_c$ on $[0,c)$ in which every vertex has indegree $r_c$ and outdegree $r_c$, such that $\{\vec L_c:r_c>0\}$ pack arc-disjointly into $\vec G_L^\circ$.
\end{theorem}

We construct $\{\vec L_c\}$ directly at the vertex level by scanning $s=0,1,\ldots,g-3$. Call each active cut $c$ a \emph{color} of multiplicity $r_c$, and define its \emph{pre-pay indicator} $\varepsilon_c\in\{0,1\}$ by
\[
 \varepsilon_{2t+1}=\mathbf1_{\{r_{2t+1}>0\text{ and }\ell_{2t+1}=\ell_{t+1}\}}\quad(1\le t<m_0),
 \qquad \varepsilon_c=0\quad(\text{otherwise}).
\]

\begin{lemma}[Pre-pay structure]\label{lem:prepay}
For every $1\le t<m_0$ with $r_{2t+1}>0$, we have $\ell_{2t+1}\ge\ell_{t+1}$. Moreover, if $\varepsilon_{2t+1}=1$, then $t\ge3$, $r_t=0$, $r_{2t-1}=r_{2t}=r_{2t+1}=1$, $\varepsilon_{2t-1}=0$, and $\ell_{2t-1}-\ell_t=1$.
\end{lemma}
\begin{proof}
Since $r_3=0$ by (P3), we have $t\ge2$, so $t-1\in[1,m_0-2]$. Applying (P5)(a) at $s=t-1$ gives $\ell_{2t-1}\ge\ell_{t+1}$, with $r_{2t-1}\le1$ on equality. In either case $\ell_{2t}=\ell_{2t-1}+1-r_{2t-1}\ge\ell_{t+1}$ (using $r_{2t-1}\le1$ when $\ell_{2t-1}=\ell_{t+1}$, and $r_{2t-1}\le2$ from (P2) when $\ell_{2t-1}\ge\ell_{t+1}+1$). Since $r_{2t+1}>0$, (P4) gives $r_{2t}\le1$, so $\ell_{2t+1}=\ell_{2t}+1-r_{2t}\ge\ell_{2t}\ge\ell_{t+1}$.

Now suppose $\ell_{2t+1}=\ell_{t+1}$. By (P5)(b) at $s=t$, we must have $r_t=0$; hence $t\ge3$ (as $r_2=1$) and $\ell_{t+1}=\ell_t+1$. Equality throughout $\ell_{2t+1}\ge\ell_{2t}\ge\ell_{t+1}$ gives $\ell_{2t+1}=\ell_{2t}=\ell_{t+1}$, so $r_{2t}=1$ by \eqref{eq:r}. Then (P4) forces $r_{2t-1}\le1$ and $r_{2t+1}\le1$, giving $r_{2t+1}=1$. Finally, $\ell_{2t-1}\ge\ell_{t+1}=\ell_{2t}$ and $r_{2t-1}=1+\ell_{2t-1}-\ell_{2t}\le1$ force $\ell_{2t-1}=\ell_{2t}=\ell_t+1$, which gives $r_{2t-1}=1$, $\ell_{2t-1}-\ell_t=1$, and $\varepsilon_{2t-1}=0$.
\end{proof}

\subsection{The directed vertex scan and its invariants}
At stage $s$ ($0\le s\le g-3$), let $\pi^{\mathrm{out}}_{cp}$ and $\pi^{\mathrm{in}}_{cp}$ ($p<s$) count the unmatched outgoing and incoming stubs of active color $c>s$ at $p$ waiting to connect to $[s,c)$, setting $\pi^{\mathrm{out}}_{cp}=\pi^{\mathrm{in}}_{cp}=0$ for $p\ge s$. Write $a=\min(s,c-s)$ and $f_c(s)=r_ca-\varepsilon_c\mathbf1_{\{c=2s+1\}}$. For \emph{both} $\pi\in\{\pi^{\mathrm{out}},\pi^{\mathrm{in}}\}$, we maintain at the start of stage $s$ (and at its end for $c>s+1$, writing $\pi'_{cp}$ and $a'=\min(s+1,c-s-1)$):
\begin{enumerate}
\item[\textup{(V1)}] $\sum_{p<s}\pi_{cp}=f_c(s)$, $0\le\pi_{cp}\le r_c$ for $p<s$, and $\pi_{cp}=0$ for $p>a$.
\item[\textup{(V2)}] Whenever $r_c=2$ and $c\le2s$: $\pi_{cp}\in\{1,2\}$ for $p<a$, and if $c<2s$ then $\pi_{c,a}\in\{0,1\}$, with $\pi_{c,a}=1$ whenever $r_s=0$.
\end{enumerate}
If $\pi_{cp}>0$ for $p<s$, then $p\le a\le c-s$, so $p+s\le c\le g-2<g-1$ by (P3); hence every arc $(p,s)$ or $(s,p)$ placed between $p<s$ and $s$ lies in $\vec G_L^\circ$.

At stage $s$, initialize two independent capacity-$1$ pools on $\{0,\ldots,s-1\}$: $\mathrm{cap}^+[p]=1$ for arcs $(p,s)$ and $\mathrm{cap}^-[p]=1$ for arcs $(s,p)$. Process active colors $c>s$ in increasing order with backward demands
\[
 (\alpha^+_c,\alpha^-_c)=\begin{cases}
  (r_c,r_c) & (s<c\le2s),\\
  (1-\varepsilon_c,\,r_c-1) & (c=2s+1),\\
  (0,\varepsilon_c) & (c=2s+3),\\
  (0,0) & (\text{otherwise}).
 \end{cases}
\]
On each side---$(\pi^{\mathrm{out}},\mathrm{cap}^+,\alpha^+_c)$ placing arcs $(p,s)$ and $(\pi^{\mathrm{in}},\mathrm{cap}^-,\alpha^-_c)$ placing arcs $(s,p)$---satisfy demand $\alpha$ by scanning $p=\min(a,s-1),\ldots,0$ right-to-left in at most two passes, stopping as soon as $\alpha$ arcs are placed:
\begin{enumerate}
\item \emph{Excess pass:} place an arc at $p$ (decrementing $\mathrm{cap}[p]$ and $\pi_{cp}$) whenever $\mathrm{cap}[p]=1$ and $\pi_{cp}>(r_c-1)\mathbf1_{\{p<a\}}$ (that is, $\pi_{cp}\ge1$ when $r_c=1$ or $p=a$, and $\pi_{cp}=2$ when $r_c=2$ and $p<a$).
\item \emph{Base pass:} if demand remains, rescan right-to-left and place an arc whenever $\mathrm{cap}[p]=1$ and $\pi_{cp}>0$.
\end{enumerate}
Each arc $(p,s)$ placed on the $+$ side enters $s$, leaving $r_c-\alpha^+_c$ incoming stubs at $s$; symmetrically, each arc $(s,p)$ placed on the $-$ side leaves $s$, leaving $r_c-\alpha^-_c$ outgoing stubs at $s$. Accordingly, set
\[
 \pi^{\mathrm{out}}_{cs}=r_c-\alpha^-_c,\qquad \pi^{\mathrm{in}}_{cs}=r_c-\alpha^+_c.
\]
Whenever both scans succeed, the total stub count on \emph{each} side changes by
\[
 -\alpha^+_c+(r_c-\alpha^-_c)=-\alpha^-_c+(r_c-\alpha^+_c)=r_c-(\alpha^+_c+\alpha^-_c)=f_c(s+1)-f_c(s),
\]
preserving the sum identity in (V1) at stage $s+1$ (and reaching $0$ after $s=c-1$, closing color $c$). It remains to verify demand feasibility, $0\le\pi'_{cp}\le r_c$, support $\le a'$, and (V2).

\paragraph{Worked scan steps ($g=19$, $\tau=\tau_-$)}
At $g=19$ ($\tau_-=47$), the active cuts with multiplicity are $2,4,5,6,7,9,9,11,12,13,14,15,17$. Writing $u\leftrightarrow v$ for the pair of opposite arcs $(u,v)$ and $(v,u)$, three steps illustrate pre-payment and the base pass:
\begin{center}
\small
\begin{tabular}{ccll}
\hline
Stage $s$ & Cut $c$ & Demands $(\alpha_c^+,\alpha_c^-)$ & Arcs placed \\
\hline
$2$ & $7$ & $(0,1)$ & $2\to0$ (pre-pay) \\
$3$ & $7$ & $(0,0)$ & none (prepaid midpoint) \\
$8$ & $9$ & $(2,2)$ & $1\leftrightarrow8$ (excess), $0\leftrightarrow8$ (base) \\
\hline
\end{tabular}
\end{center}
In the third row, $a=1$ and $\pi_{9,0}=\pi_{9,1}=1$ on each side: the excess pass takes $p=1$ ($p=a$) but skips $p=0$ ($p<a$, count~$1$), which the base pass then claims to close cut~$9$.

\subsection{Verification of the scan}
At stage $s$, let $E_p=1-\mathrm{cap}[p]\in\{0,1\}$ indicate whether $p<s$ has already been used on the current side prior to color~$c$.

\paragraph{Closing colors ($s<c\le2s$)}
Here $a=c-s\le s$, $\alpha^+_c=\alpha^-_c=r_c$, and both sides satisfy the same invariants; fix $\pi\in\{\pi^{\mathrm{out}},\pi^{\mathrm{in}}\}$ and set $\Sigma_c=\sum_{s<d<c}r_d=\sum_{p<s}E_p$. Because $r_c>0$, (P4) gives $r_{c-1}\le1$, so every $d\in(s,c)$ with $r_d=2$ has $d+1\in(s,c)$ and $r_{d+1}=0$. Pairing each such $d$ with $d+1$ partitions $\{s+1,\ldots,c-1\}$ (size $a-1$) into pairs of $r$-sum~$2$ and singletons of $r\le1$, giving
\begin{equation}\label{eq:gap}
 \Sigma_c\le a-1,
\end{equation}
with equality only if $\{s+1,\ldots,c-1\}$ is partitioned into $(2,0)$-pairs and $1$-singletons (so every $j\in(s,c)$ with $r_j=0$ follows $j-1\in(s,c)$ with $r_{j-1}=2$). Telescoping \eqref{eq:r} also gives the slack identity
\begin{equation}\label{eq:closingslack}
 \Sigma_c=a-1+\ell_{s+1}-\ell_c,\qquad
 a-\Sigma_c=1+\ell_c-\ell_{s+1}.
\end{equation}

\emph{Structure when $r_c=2$ and $a-\Sigma_c=1$.}
Suppose $r_c=2$ and $a-\Sigma_c=1$. If $a=1$, then $c=s+1$ and $r_{s+1}=2$. If $a>1$, then (P4) gives $r_{c-1}=0$, so equality in \eqref{eq:gap} forces $r_{c-2}=2$; repeating backwards shows that $\{s+1,\ldots,c-1\}$ consists entirely of $(2,0)$-pairs, so again $r_{s+1}=2$. In both cases (P4) forces $r_s=0$. Moreover, $c=2s$ cannot occur here: for $r_{2s}=2$, (P3) gives $2\le s\le m_0-2$ and (P4) gives $r_{2s-1}=0$, so (P5)(a) at $s-1$ gives $\ell_{2s}=\ell_{2s-1}+1\ge\ell_{s+1}+1$ and \eqref{eq:closingslack} yields $a-\Sigma_c\ge2$.

\emph{Subcase $r_c=1$ ($\alpha=1$).}
By (V1), $\pi_{cp}\in\{0,1\}$ with $\sum_{p\in P_a}\pi_{cp}=a$ on $P_a=\{0,\ldots,\min(a,s-1)\}$, while $\sum_{p\in P_a}E_p\le\Sigma_c\le a-1$ by \eqref{eq:gap}. Hence at least $a-\Sigma_c\ge1$ vertex $p\in P_a$ has $\pi_{cp}=1$ and $E_p=0$, and the excess pass places an arc. When $a<s$, every earlier closing color $d<c$ has support $\le d-s\le a-1$ by (V1), so $E_a=0$; testing $p=a$ first clears $\pi'_{c,a}=0$ and keeps the support within $\{0,\ldots,a-1\}$.

\emph{Subcase $r_c=2$ ($\alpha=2$).}
At $c=2s$, no arcs of color $c$ were placed at earlier stages (as $c$ is even), so $\pi_{cp}=2$ for all $p<s$ and (V2) holds on entry. Since $r_{c-1}=0$ by (P4), every earlier closing color $d\le c-2$ has support $\le a-2$, giving $E_{a-1}=0$ (and $E_a=0$ if $a<s$). When $a<s$, (V2) gives $\pi_{c,a}\in\{0,1\}$ and the excess pass clears $\pi'_{c,a}=0$ at the free vertex $a$, leaving demand $R_1=2-\pi_{c,a}\in\{1,2\}$; when $a=s$, $\pi_{c,a}=0$ and $R_1=2$. Put $J=\{p<a:\pi_{cp}=2\}$. By (V1)--(V2), $\pi_{cp}\in\{1,2\}$ for $p<a$, so
\[
 |J|=\sum_{p<a}(\pi_{cp}-1)=2a-\pi_{c,a}-a=a-2+R_1.
\]
Since at most $\Sigma_c$ vertices of $J$ have $E_p=1$, the number of free vertices in $J$ is at least
\begin{equation}\label{eq:excessslack}
 |J|-\Sigma_c=R_1+(a-\Sigma_c)-2.
\end{equation}
\begin{itemize}
\item \emph{If $a-\Sigma_c\ge2$:} by \eqref{eq:excessslack}, the excess pass satisfies all demand $R_1$ without invoking the base pass, keeping $\pi'_{cp}\in\{1,2\}$ for $p<a-1$. Since $E_{a-1}=0$ and $R_1\ge1$, vertex $a-1$ is tested first below $a$ and ends with $\pi'_{c,a-1}=1$, preserving (V1)--(V2).
\item \emph{If $a-\Sigma_c=1$:} as shown above, $c<2s$, $r_{s+1}=2$, and $r_s=0$. By (V2), $\pi_{c,a}=1$, so clearing $p=a$ leaves $R_1=1$. Earlier colors consume $\Sigma_c=a-1$ vertices inside $\{0,\ldots,a-2\}$, exhausting $\{0,\ldots,a-2\}$ and leaving $E_{a-1}=0$ with $\pi_{c,a-1}\in\{1,2\}$. Vertex $a-1$ supplies the single remaining arc (in the excess pass if $\pi_{c,a-1}=2$, or the base pass if $\pi_{c,a-1}=1$), leaving $\pi'_{cp}=\pi_{cp}\in\{1,2\}$ for $p<a-1$ and $\pi'_{c,a-1}=\pi_{c,a-1}-1\in\{0,1\}$. If $a=1$, $\pi_{c,0}+\pi_{c,1}=2$ and $\pi_{c,1}=1$ give $\pi'_{c,0}=0$, closing $c$; if $a\ge2$, $r_{s+1}=2\ne0$ ensures (V2) holds at stage $s+1$.
\end{itemize}

\paragraph{Midpoint, pre-pay, and opening colors ($c>2s$)}
Colors with $(\alpha^+_c,\alpha^-_c)=(0,0)$ set $\pi^{\mathrm{out}}_{cs}=\pi^{\mathrm{in}}_{cs}=r_c$, preserving (V1). Positive demands for $c>2s$ occur only when $s<m_0$, where telescoping \eqref{eq:r} gives the residual capacity on \emph{each} side after all closing colors as $K_s=s-\sum_{s<d\le2s}r_d=\ell_{2s+1}-\ell_{s+1}$. At $s=0$, (P3) gives $r_1=r_3=0$; at $s=1$, $r_3=0$ and Lemma~\ref{lem:prepay} gives $\varepsilon_5=0$. For $2\le s<m_0$:
\begin{itemize}
\item \emph{Midpoint $c=2s+1$ ($r_c>0$):} If $\varepsilon_c=1$, Lemma~\ref{lem:prepay} gives $r_c=1$, so $(\alpha^+_c,\alpha^-_c)=(0,0)$ and $\pi^{\mathrm{out}}_{cs}=\pi^{\mathrm{in}}_{cs}=1$. If $\varepsilon_c=0$, Lemma~\ref{lem:prepay} gives $K_s\ge1$, and since $\varepsilon_c=0$ no arc of color $c$ was placed before stage $s$, so $\pi^{\mathrm{out}}_{cp}=\pi^{\mathrm{in}}_{cp}=r_c\ge1$ for all $p<s$. Hence $\alpha^+_c=1\le K_s$ and $\alpha^-_c=r_c-1\in\{0,1\}\le K_s$ succeed; setting $\pi^{\mathrm{out}}_{cs}=1$ and $\pi^{\mathrm{in}}_{cs}=r_c-1$ preserves (V1) and, when $r_c=2$, leaves $\pi'_{cp}\in\{1,2\}$ ($p<s$) and $\pi'_{cs}=1$ on both sides, establishing (V2) at stage $s+1$.
\item \emph{Pre-pay $c=2s+3$ ($\varepsilon_c=1$):} Lemma~\ref{lem:prepay} at $t=s+1$ gives $r_{2s+3}=r_{2s+1}=1$, $\varepsilon_{2s+1}=0$, and $K_s=1$. Because midpoint $2s+1$ has $\alpha^-_{2s+1}=0$, all $K_s=1$ capacity remains on the $-$ side; since $\pi^{\mathrm{in}}_{cp}=1$ for all $p<s$, the $-$ scan places $\alpha^-_c=1$ arc, and setting $\pi^{\mathrm{out}}_{cs}=0$, $\pi^{\mathrm{in}}_{cs}=1$ preserves (V1).
\end{itemize}
By induction on $s=0,\ldots,g-3$, every active color $c$ closes at $s=c-1$ with $\pi^{\mathrm{out}}=\pi^{\mathrm{in}}=0$, giving every vertex in $[0,c)$ indegree $r_c$ and outdegree $r_c$ inside $\vec G_L^\circ$ without repeated arcs. This proves Theorem~\ref{thm:onesided}.

\section{Reflection, directed doubling, and lifting}\label{sec:lift}
\subsection{Reflection and directed doubling}
Let $\vec K_g$ be the complete loopless digraph on $[0,g)$, and let $\vec G_R^\circ$ be the image of $\vec G_L^\circ$ under $x\mapsto g-1-x$, with arc set $\{(x,y):x\ne y,\,x+y>g-1\}$. Thus $\vec G_L^\circ$ and $\vec G_R^\circ$ are pair-disjoint subdigraphs of $\vec K_g$.

A \emph{derangement} on $[0,g)$ is a fixed-point-free permutation $\pi$ (a spanning $1$-regular subdigraph of $\vec K_g$), \emph{split at cut $c$} ($1\le c<g$) if $\pi([0,c))=[0,c)$. Write $R_{\mathrm{L}}(g)$ for the maximum number of pairwise arc-disjoint split derangements in $\vec K_g$. For odd $g\ge7$, Theorem~\ref{thm:onesided} at $\tau_-$ packs $r_c^{(\tau_-)}$-regular subdigraphs $\vec L_c$ on $[0,c)$ into $\vec G_L^\circ$, while Theorem~\ref{thm:onesided} at $\tau_+$ reflected via $x\mapsto g-1-x$ packs $r_{g-c}^{(\tau_+)}$-regular subdigraphs on $[c,g)$ into $\vec G_R^\circ$, where $r_{g-c}^{(\tau_+)}=r_c^{(\tau_-)}$ by \eqref{eq:reflectdiff}. Their union at each active cut $c$ is a spanning $r_c^{(\tau_-)}$-regular subdigraph of $\vec K_g$ split at $c$: it is already a split derangement when $r_c^{(\tau_-)}=1$, and decomposes into two arc-disjoint split derangements when $r_c^{(\tau_-)}=2$ by $2$-coloring the even cycles of its $2$-regular out--in bipartite graph. Since $g-1-D(g)=0$ for $g\in\{1,3\}$ and $5-1-D(5)=1$ is realized on $[0,5)$ by $(0\,1)(2\,3\,4)$ split at $2$, we obtain
\begin{equation}\label{eq:RLodd}
 R_{\mathrm{L}}(g)\ge g-1-D(g)\qquad(\text{for all odd }g\ge1).
\end{equation}

\begin{lemma}[Directed doubling]\label{lem:double}
For every integer $g\ge1$, $R_{\mathrm{L}}(2g)\ge R_{\mathrm{L}}(g)+g-1$.
\end{lemma}
\begin{proof}
Index $[0,2g)$ in pairs as $(0,0),(0,1),\ldots,(g-1,0),(g-1,1)$. First, each split derangement $\pi$ in an optimal packing of size $R_{\mathrm{L}}(g)$ on $[0,g)$ lifts to $(z,b)\mapsto(\pi(z),b)$, which uses only arcs within $\{(z,0)\}$ and $\{(z,1)\}$ and is split at $2a$ whenever $\pi$ is split at $a$. Second, for each $1\le k<g$, the fixed-point-free involution swapping $(z,0)\leftrightarrow((k-1-z)\bmod g,\,1)$ preserves $[0,2k)$ and $[2k,2g)$ (as $z\mapsto(k-1-z)\bmod g$ preserves $[0,k)$ and $[k,g)$); these $g-1$ cross-derangements are pairwise arc-disjoint because $z+y\equiv k-1\pmod g$ determines $k$ uniquely. Together they give $R_{\mathrm{L}}(g)+g-1$ arc-disjoint split derangements.
\end{proof}

Since $D(2g)=D(g)+1$, induction on $v_2(g)$ via \eqref{eq:RLodd} and Lemma~\ref{lem:double} gives $R_{\mathrm{L}}(g)\ge g-1-D(g)$ for all $g\ge1$. Identifying the opposite arcs $(x,y),(y,x)$ of $\vec K_g$ with the two parallel edges on $\{x,y\}$ in $2K_g$ maps pairwise arc-disjoint split derangements in $\vec K_g$ to pairwise edge-disjoint split spanning $2$-factors in $2K_g$ with the same cuts. Letting $B(g)$ denote the maximum number of edge-disjoint split spanning $2$-factors in $2K_g$, we have
\[
 B(g)\ge R_{\mathrm{L}}(g)\ge g-1-D(g)\qquad(\text{for all }g\ge1).
\]

\subsection{Lifting to the complete graph}
Decompose the multigraph $\mathcal G_g$ of Section~\ref{sec:equivalence} into two copies of $2K_g$ plus the $g$ loops. Pack $B(g)$ split spanning $2$-factors into the first copy of $2K_g$, and partition the second copy of $2K_g$ together with the $g$ loops into $g$ \emph{base $2$-factors} $F_0,\ldots,F_{g-1}$: for $0\le k<g$, $F_k$ places a loop at each fixed point and a double edge on each $2$-orbit of $z\mapsto(k-z)\bmod g$. Since $z+y\equiv k\pmod g$ determines $k$ uniquely, $F_0,\ldots,F_{g-1}$ partition the second $2K_g$ and the loops; moreover, for $0\le k\le g-2$, $F_k$ preserves $[0,k+1)$ and $[k+1,g)$, so $F_k$ is split at cut $k+1$.

Combining both families in $\mathcal G_g$ and applying Corollary~\ref{cor:packing}, Lemma~\ref{lem:split}, and Theorem~\ref{thm:universal} ($D(2g)=D(g)+1$) gives the sandwich
\begin{equation}\label{eq:Wlower}
\begin{aligned}
 g-1-D(g)&\le R_{\mathrm{L}}(g)\le B(g)\le R(g)-(g-1)\\
 &=W(K_{2g})-(3g-2)\le g-1-D(g).
\end{aligned}
\end{equation}
Equality holds throughout \eqref{eq:Wlower}: for every integer $g\ge1$, $R_{\mathrm{L}}(g)=B(g)=g-1-D(g)$, $R(g)=2g-2-D(g)$, and $W(K_{2g})=4g-3-D(g)$.

\section{Extremal values and consequences}\label{sec:mainproof}
\begin{proof}[Proof of Theorem~\ref{thm:extremal}]
Even orders $n=2g$ are established by \eqref{eq:Wlower}. For odd $n\ge3$, attaching a pendant edge of color $W(K_{n-1})+1$ to an endpoint of an edge of color $W(K_{n-1})$ in an optimal coloring of $K_{n-1}$ gives
\[
 M(n)\ge W(K_{n-1})+1=2n-3-D(n-1).
\]
Since $D(n)-D(n-1)\in\{0,1\}$ for odd $n$ (Lemma~\ref{lem:ceiling}), Theorem~\ref{thm:universal} yields $\W(n)-1\le M(n)\le\W(n)$, with $M(n)=\W(n)$ whenever $D(n)=D(n-1)+1$. Writing $2^k<n<2^{k+1}$, we have $D(n)=D(n-1)+1$ if and only if either $n-1=2^k$ ($D(n-1)=k$, $D(n)=k+1$) or $n-1>2^k$ and the indicator in Lemma~\ref{lem:ceiling} switches from $0$ at $n-1$ to $1$ at $n$, namely $n-1=3\cdot2^{k-1}$ ($k\ge2$). These are precisely the families $n=2^j+1$ and $n=3\cdot2^j+1$ ($j\ge1$).
\end{proof}

\begin{corollary}[Uniqueness and rigidity at dyadic orders]\label{cor:dyadicunique}
For every integer $q\ge1$, $K_n$ is the unique interval-colorable simple graph (up to isomorphism) on $n=2^q$ vertices attaining $W(G)=\W(n)=2n-2-q$. Moreover, for every interval $\W(n)$-coloring of $K_n$ and every refined event path, $b_x=\min(x,n-x)$, $U(x)=V_n(x)$ for all $0\le x\le n$, and the color multiplicities satisfy
\[
 \lambda_x=1+v_2(x)\qquad(1\le x<n),
\]
where $v_2(x)$ is the $2$-adic valuation of $x$.
\end{corollary}
\begin{proof}
Fix an interval $\W(n)$-coloring of $G$ on $n=2^q$ vertices. Since $U(1)+U(n-1)=q=V_n(1)+V_n(n-1)$ and $U\ge V_n$ (Theorem~\ref{thm:pointwise}), we have $U(1)=V_n(1)$ and $U(n-1)=V_n(n-1)$. Suppose $U(x)=V_n(x)$ at $x=2^j\le n/2$. Then $U\ge V_n$ implies $\Delta_bU(x)\le\Delta_bV_n(x)$ for every admissible $b$. We cannot have $b_x=0$ (as $2=\Delta_1U(x)\le\Delta_1V_n(x)\le1$), nor $0<b_x<x$ (taking $m=q-j$ in Lemma~\ref{lem:boros} at $(x/n,b_x/n)$ gives $a_m=0$ and $h_m=\phi(b_x/x)>0$, so $\Delta_{b_x}V_n(x)<b_x\le\Delta_{b_x}U(x)$, impossible). Hence $b_x=x$, and $x\le\Delta_xU(x)\le\Delta_xV_n(x)=x$ together with $U(0)=V_n(0)=0$ forces $U(2x)=V_n(2x)$. Inducting from $x=1$ to $x=n/2$ gives $|S_{n/2}|=2b_{n/2}=n$ and $\tfrac n2=\Delta_{n/2}U(n/2)\ge\tfrac{n^2}{2}-e_{n/2}$ by \eqref{eq:jump}, whence $e(G)=e_{n/2}\ge\binom n2$ and $G\cong K_n$.

In $K_n$, any two vertex spectra share the color of the edge between them, so by the Helly property some color $t^*$ belongs to every spectrum $[s_v,e_v]$. In Lemma~\ref{lem:refine}, all $n$ entries therefore precede color $t^*$ and all $n$ exits follow it, giving $b_x=\min(x,n-x)$ for all $0\le x\le n$. Put $F=U-V_n\ge0$. Since $U(1)=q/2$ gives $2U(x)=qx-2C(x)\equiv qx\pmod2$ and each summand of $2V_n(x)=\sum_{k=1}^q\dist(x,2^k\mathbb Z)$ has the parity of $x$, $F$ is integer-valued with $F(0)=F(1)=F(n-1)=F(n)=0$. Full-step comparison at $1\le x\le n/2$ ($b_x=x$) gives $F(2x)\le2F(x)$. Moreover, $\tfrac12\dist(\cdot,2^k\mathbb Z)$ has unit second difference $+1$ at odd multiples of $2^{k-1}$, $-1$ at multiples of $2^k$, and $0$ elsewhere; summing over $1\le k\le q$ gives $\Delta_1V_n(x)=1-v_2(x)$ ($1\le x<n$). At odd $x$, $\Delta_1V_n(x)=1$, so $\Delta_1F(x)=(2-\lambda_x)-1\le1$.

If $F=0$ on $[0,2^{j-1}]\cap\mathbb Z$ ($1\le j\le q$), then $0\le F(2y)\le2F(y)=0$ vanishes at all even points of $[0,2^j]$ (since $y\le2^{j-1}\le n/2$), and each odd $x\in[0,2^j]$ then satisfies $2F(x)=\Delta_1F(x)\le1$, forcing $F(x)=0$ by integrality. Induction from $j=1$ to $q$ gives $F=0$ on $[0,n]$. Thus $U=V_n$ and $\lambda_x=2-\Delta_1V_n(x)=1+v_2(x)$.
\end{proof}

\subsection{Constant-zero-diagonal Latin squares at every order}
\begin{corollary}[Constant-zero-diagonal Latin squares at all orders]\label{cor:latin}
For every integer $n\ge1$, $R_{\mathrm{L}}(n)=n-1-D(n)$. Equivalently, every constant-zero-diagonal Latin square of order $n$ has at least $D(n)$ nonzero symbols whose permutations preserve no nonempty proper initial segment, and this bound is attained at every order $n\ge1$ (and by a symmetric square if and only if $n$ is even or $n=1$).
\end{corollary}
\begin{proof}
Sandwich \eqref{eq:Wlower} at $g=n$ (applying Theorem~\ref{thm:universal} at order $2n$, whether $n$ is even or odd) gives $R_{\mathrm{L}}(n)=n-1-D(n)$ for every $n\ge1$. By Hall's theorem \cite{Hall35} on the $(n-1)$-regular bipartite graph of off-diagonal cells of $[0,n)^2$, any packing of pairwise arc-disjoint derangements extends to the $n-1$ nonzero symbols of a constant-zero-diagonal Latin square. For even $n$, Theorem~\ref{thm:extremal} and Lemma~\ref{lem:split} on $[0,n)$ with pairs $P_k=\{2k,2k+1\}$ ($0\le k<n/2$, so $\bigcup_{k<a}P_k=[0,2a)$) give a $1$-factorization of $K_n$ with $n-1-D(n)$ factors preserving nonempty proper initial segments, and placing $0$ on the diagonal and the index of the factor containing $ij$ in cells $(i,j)$ and $(j,i)$ ($i\ne j$) yields a symmetric extremizer (while $n=1$ is trivial). For odd $n\ge3$, a symmetric constant-zero-diagonal Latin square cannot exist because its nonzero symbols would be fixed-point-free involutions on an odd set.
\end{proof}

\section{An output-optimal construction algorithm}\label{sec:algorithm}
We analyze the running time on a word-RAM with $\Theta(\log n)$-bit words.

\begin{theorem}[Output-optimal construction]\label{thm:algorithm}
For every positive even integer $n$, an interval edge-coloring of $K_n$ of span $W(K_n)=2n-2-D(n)$ can be constructed deterministically in $O(n^2)$ time and $O(n^2)$ words of space; likewise, for every integer $n\ge1$, a constant-zero-diagonal Latin square of order $n$ attaining Corollary~\ref{cor:latin} can be constructed in $O(n^2)$ time and space. Both bounds are asymptotically optimal when the full output is held in memory.
\end{theorem}

\subsection{Quadratic-time execution of the directed vertex scan}
For odd $g\ge7$, computing $r^{(\tau_-)},r^{(\tau_+)}$ (via doubled integers $2H_\tau(i)$) and $(\varepsilon_c)$ takes $O(g)$ time, and storing $(\pi^{\mathrm{out}}_{cp}),(\pi^{\mathrm{in}}_{cp})$ uses $O(g^2)$ words. At stage $s$, each direction $\sigma\in\{+,-\}$ maintains a frontier pointer through $p<s$ and a stack of vertices $p\le\min(s-1,a_c)$ ($a_c=\min(s,c-s)$, written $a$ below) with residual capacity~$1$, in strictly increasing order. Because $\min(s-1,c-s)$ is nondecreasing in $c>s$, we push newly eligible vertices before scanning color~$c$. When $\alpha_c^\sigma>0$, we pop from stack~$\sigma$: any vertex receiving an arc drops capacity to $0$ and is discarded permanently for the rest of stage~$s$, whereas a vertex contributing zero arcs in the excess pass is saved in a single variable $\mathrm{skip}$.

At most one popped vertex is skipped during any scan with $\alpha_c^\sigma>0$:
\begin{itemize}
\item For closing $r_c=1$, $\sum_{p=0}^{\min(a,s-1)}(1-\pi_{cp})=\mathbf1_{\{a<s\}}\le1$, so at most one vertex has $\pi_{cp}=0$.
\item For closing $r_c=2$, put $\tilde\pi_{cp}=\pi_{cp}-1\in\{0,1\}$ ($p<a$); then $\sum_{p=0}^{a-1}(1-\tilde\pi_{cp})=\pi_{c,a}\in\{0,1\}$ (with $\pi_{c,a}=0$ if $a=s$). If $a<s$ and $\pi_{c,a}=1$, then $p=a$ (at the top of the stack since $E_a=0$) receives an arc and is discarded, and at most one $p<a$ has $\tilde\pi_{cp}=0$; if $\pi_{c,a}=0$, then $p=a$ is skipped (when $a<s$) and every $p<a$ has $\tilde\pi_{cp}=1$.
\item For midpoint and pre-pay scans ($c>2s$ with $\alpha_c^\sigma>0$), every $p<s$ has $\pi_{cp}=r_c\ge1$, giving zero skips.
\end{itemize}
If the base pass is invoked (closing $r_c=2$ with $a-\Sigma_c=1$, where $\pi_{c,a}=1$ discards $p=a$ and all $p<a-1$ already have capacity $0$), the stack is empty and $\mathrm{skip}=a-1$ supplies the remaining arc and is discarded. Otherwise, if $\mathrm{skip}$ is set, every other popped vertex was discarded permanently, so pushing $\mathrm{skip}$ back preserves strictly increasing stack order. Each color performs at most $r_c+1\le3$ pops and $1$ re-push per direction, plus at most $s$ frontier pushes across stage~$s$, giving $O(g^2)$ total time.

\subsection{Factor decomposition, doubling, and completion}
At an odd core $u\ge7$, each cut $c$ with $r_c=2$ forms a $2$-regular spanning subdigraph of $\vec K_u$, which splits into two derangements in $O(u)$ time ($O(u^2)$ overall) by $2$-coloring the even cycles of its $2$-regular out--in bipartite graph. For $g=2^ku$ ($u$ odd), the odd core and $k$ doubling steps (Lemma~\ref{lem:double}) take $O(u^2)+\sum_{j=1}^k O((2^ju)^2)=O(g^2)$ time. Extracting the remaining $D(g)$ derangements from the residual $D(g)$-regular bipartite graph of size $gD(g)$---directly for $D(g)\le1$, by alternating Euler circuits for $D(g)=2$, and via Hopcroft--Karp \cite{HK} in $O(D(g)\cdot g^{1/2}\cdot gD(g))=O(g^{3/2}(\log g)^2)=o(g^2)$ time for $D(g)\ge3$---gives the $O(n^2)$ Latin-square construction for every $n\ge1$.

For $K_{2g}$, dropping arc orientations into the first copy of $2K_g$, building the $g$ base $2$-factors in $\mathcal G_g$, orienting Euler circuits of the residual $2D(g)$-regular multigraph and extracting $D(g)$ $2$-factors in $o(g^2)$ time as above, detaching $\mathcal G_g$ into $K_{2g}$ via Lemma~\ref{lem:detach} in $O(g)$ time per vertex, bucket-sorting split $1$-factors by cut, and assigning colors via Lemma~\ref{lem:split} all take $O(g^2)=O(n^2)$ time and space, proving Theorem~\ref{thm:algorithm}.

\section{Exact clique-restricted and balanced multipartite spans}\label{sec:turan}
Retaining $e_x=|E(G[S_x])|$ in Lemma~\ref{lem:pot} and incorporating the integer remainder of Tur\'an's theorem yields sharp bounds under clique restrictions. With $P(t)=\{t\}(1-\{t\})$ as in Lemma~\ref{lem:boros}, put
\begin{equation}\label{eq:perh}
 h(t)=\tfrac12\T(t)-P(t)=\tfrac14\bigl(\T(2t)-P(2t)\bigr)=\frac14\sum_{m=0}^{\infty}2^{-m}P(2^{m+1}t),
\end{equation}
where both equalities follow directly from \eqref{eq:parabola}.

\begin{lemma}[Periodic Takagi--parabola inequality]\label{lem:periodic}
For all real $u,v$,
\begin{equation}\label{eq:periodic}
 \Delta_v h(u)=\frac12P(2v)-\frac12\sum_{m=0}^{\infty}2^{-m}\pos{\phi(2^{m+1}v)-\phi(2^{m+1}u)}\le\frac12P(2v),
\end{equation}
and $0\le h(u)\le1/9$.
\end{lemma}
\begin{proof}
Applying $\Delta_sP(t)=2\phi(s)^2-2\pos{\phi(s)-\phi(t)}$ termwise to \eqref{eq:perh} and evaluating $\sum_{m\ge0}2^{-m}\phi(2^{m+1}v)^2=P(2v)$ via \eqref{eq:parabola} gives \eqref{eq:periodic}. Grouping \eqref{eq:perh} in pairs and using $P(t)+\tfrac12P(2t)=2\phi(t)-3\phi(t)^2=\tfrac13-3(\phi(t)-\tfrac13)^2\le\tfrac13$ yields $0\le h(u)\le\tfrac14\sum_{j\ge0}4^{-j}\cdot\tfrac13=\tfrac19$.
\end{proof}

For $r,n\ge2$, let $M_r(n)$ be the maximum of $W(G)$ over $n$-vertex interval-colorable $K_{r+1}$-free graphs, and set
\[
 F_r(n)=\left(2-\frac2r\right)n-r\T(1/r)+\frac{2r}{n}h(n/r).
\]

\begin{theorem}[Tur\'an-type extremal bound]\label{thm:turan}
For all integers $r,n\ge2$,
\begin{equation}\label{eq:turanupper}
 M_r(n)\le\min\{\W(n),\floor{F_r(n)}\}.
\end{equation}
For every even $n$ with $r\mid 2n$,
\begin{equation}\label{eq:turanexact}
 M_r(n)=\left(2-\frac2r\right)n-D(r).
\end{equation}
In particular, for each fixed $r\ge2$, $M_r(n)=(2-2/r)n-O_r(1)$ as $n\to\infty$.
\end{theorem}
\begin{proof}[Proof of the upper bound]
Partitioning $2b$ vertices into $r$ parts as equally as possible gives the exact Tur\'an number
\[
 t_r(2b)=\left(2-\frac2r\right)b^2-\frac r2P(2b/r),
\]
so \eqref{eq:jump} yields $\Delta_{b_x}U(x)\ge 2b_x^2/r+\tfrac r2P(2b_x/r)$ when $b_x\ge1$. Define
\[
 V_r(x)=\frac{x(n-x)}r+rh(x/r)-\frac{rx}{n}h(n/r).
\]
Then $V_r(0)=V_r(n)=0$, and Lemma~\ref{lem:periodic} gives $\Delta_bV_r(x)\le2b^2/r+\tfrac r2P(2b/r)$ for every admissible step $b$. At $b_x=0$, taking $b=1$ gives $\Delta_1V_r(x)\le 2/r+\tfrac r2P(2/r)=1<2=\Delta_1U(x)$ (as $r\ge2$). Lemma~\ref{lem:compare} applied to $U(x)$ and $U(n-x)$ therefore gives $U(1)\ge V_r(1)$ and $U(n-1)\ge V_r(1)$, whence
\[
 d=U(1)+U(n-1)\ge 2V_r(1)=\frac{2n}{r}-2+r\T(1/r)-\frac{2r}{n}h(n/r).
\]
Combining $w=2n-2-d\le F_r(n)$ with Theorem~\ref{thm:universal} and integrality proves \eqref{eq:turanupper}.
\end{proof}

One unified layering and blow-up lemma supplies all matching lower bounds.
\begin{lemma}[Layering and blow-up of regular interval colorings]\label{lem:layer}
Let $J$ be a simple $d$-regular graph ($d\ge1$) on $p$ vertices with an interval $w_0$-coloring $C$ and vertex starts $(s_i)$, and let $L\ge1$.
\begin{enumerate}
\item[\textup{(a)}] Fix $k\in\{\min(2,L),\ldots,L\}$, and let $J^{(L,k)}$ be the graph on $\{0,\ldots,L-1\}\times V(J)$ with edges $(j,i)(j',i')$ whenever $ii'\in E(J)$ and $|j-j'|<k$. Coloring $(j,i)(j',i')$ by $C_{ii'}+d(j+j')$ gives an interval coloring of span $w_0+2d(L-1)$ preserving any $r$-partition of $J$. For $k=L$, $J^{(L,L)}$ is the independent-set blow-up $J[\overline{K}_L]$.
\item[\textup{(b)}] Adding the matching edges $(j,i)(j+1,i)$ ($0\le j<L-1$) to $J^{(L,\min(2,L))}$ gives the strong product $P_L\boxtimes J$, which admits an interval coloring of span $w_0+(2d+1)(L-1)$ with $\tfrac{3d+2}{2}pL-(d+1)p$ edges and clique number $2\omega(J)$ for $L\ge2$.
\end{enumerate}
\end{lemma}
\begin{proof}
In \textup{(a)}, at any vertex $(j,i)$ and layer $j'$ with $|j'-j|<k$, the edges to $\{(j',i'):i'\in N_J(i)\}$ receive colors $[s_i+d(j+j'),\,s_i+d(j+j'+1)-1]$ bijectively; as $j'$ runs over the contiguous set $\{j'\in[0,L):|j'-j|<k\}$, these intervals abut into one contiguous spectrum. Globally, every integer $t\in\{0,\ldots,2L-2\}$ is realized as $j+j'$ with $|j-j'|\le1$ via $(j,j')=(\floor{t/2},\ceil{t/2})$, covering $[1+dt,w_0+dt]$; since $w_0\ge d$, consecutive blocks overlap or abut to cover $[1,w_0+2d(L-1)]$.

In \textup{(b)}, color $(j,i)(j,i')$ by $C_{ii'}+j(2d+1)$, $(j,i)(j+1,i')$ ($ii'\in E(J)$) by $C_{ii'}+d+j(2d+1)$, and $(j,i)(j+1,i)$ by $s_i+2d+j(2d+1)$. At $(j,i)$, the incoming ($j\ge1$), internal, and outgoing ($j\le L-2$) blocks $[s_i-d-1,s_i-1]$, $[s_i,s_i+d-1]$, and $[s_i+d,s_i+2d]$ shifted by $j(2d+1)$ abut contiguously. Layer~$j$ covers $[1,w_0]+j(2d+1)$, cross-edges on interface $(j,j+1)$ cover $[1+d,w_0+d]+j(2d+1)$, and choosing $i$ with $s_i=1$ gives a matching edge of color $(2d+1)+j(2d+1)$ bridging interface $(j,j+1)$ to layer~$j+1$ (since $w_0\ge d$). Counting $dp/2$ edges per layer and $(d+1)p$ per interface gives $m$, and any clique meets at most two consecutive layers, each in a clique of $J$, giving $\omega(P_L\boxtimes J)=2\omega(J)$ for $L\ge2$.
\end{proof}

\begin{corollary}[Chains of complete graphs]\label{cor:strong}
For even $p\ge2$ and $L\ge1$, $P_L\boxtimes K_p$ has $n=pL$ vertices, $m=\tfrac{3p-1}{2}n-p^2$ edges, clique number $2p$ for $L\ge2$ ($p$ for $L=1$), and an interval coloring of span $(2-1/p)n-1-D(p)$.
\end{corollary}
\begin{proof}
Apply Lemma~\ref{lem:layer}\textup{(b)} to an optimal coloring of $K_p$ from Theorem~\ref{thm:extremal} ($d=p-1$, $w_0=2p-2-D(p)$).
\end{proof}

\begin{proof}[Completion of the proof of Theorem~\ref{thm:turan}]
When $n$ is even and $r\mid2n$, we have $2(n/r)\in\mathbb Z$, so $h(n/r)=0$ by \eqref{eq:perh}; since $(2-2/r)n\in\mathbb Z$, \eqref{eq:turanupper} gives $M_r(n)\le(2-2/r)n-D(r)$. For the matching lower bounds:
\begin{itemize}
\item If $r\equiv0\pmod4$, put $p=r/2$ (even, $p\mid n$) and apply Corollary~\ref{cor:strong} with $L=n/p$, using $\omega\le 2p=r$ and $D(r)=D(p)+1$.
\item If $r\equiv2\pmod4$, then $2\mid n$ and $r\mid2n$ imply $r\mid n$; apply Lemma~\ref{lem:layer}\textup{(a)} ($k=L$) to $J=K_r$ ($d=r-1$, $w_0=2r-2-D(r)$, $L=n/r$).
\item If $r$ is odd, then $2r\mid n$. In an optimal coloring of $K_{2r}$ (span $4r-3-D(r)$), all $2r$ vertex spectra pairwise intersect and hence share a color $c^*$ by the Helly property; deleting the perfect matching of color $c^*$ and decrementing colors $>c^*$ yields an interval coloring of $J=K_{2,\ldots,2}$ ($r$ parts of size $2$, degree $d=2r-2$, span $w_0=4r-4-D(r)$). Apply Lemma~\ref{lem:layer}\textup{(a)} ($k=L$) with $L=n/(2r)$.
\end{itemize}
In every case the span is $(2-2/r)n-D(r)$. For fixed $r$ and general $n\ge2r$, adding fewer than $2r$ isolated vertices to the extremizer at $2r\floor{n/(2r)}$ gives $M_r(n)=(2-2/r)n-O_r(1)$ by \eqref{eq:turanupper} and Lemma~\ref{lem:periodic}.
\end{proof}

\begin{corollary}[Exact span of balanced complete multipartite graphs]\label{cor:multipartite}
For all integers $r\ge2$ and $a\ge1$, the balanced complete $r$-partite graph $K_{a,\ldots,a}$ is interval-colorable if and only if $ra$ is even \cite[Corollary~1]{KaP06} (see also \cite{PetBal}), and whenever $ra$ is even,
\[
 W(K_{a,\ldots,a})=2(r-1)a-D(r),
\]
constructible in $O((ra)^2)$ time. In particular, every cocktail-party graph ($r=g\ge2$, $a=2$) satisfies $W(K_{2g}-M)=4g-4-D(g)$, and whenever $n$ is even and $r\mid n$ the Tur\'an graph $T_r(n)=K_{n/r,\ldots,n/r}$ attains $M_r(n)$ in Theorem~\ref{thm:turan}.
\end{corollary}
\begin{proof}
In any interval coloring of a $d$-regular graph ($d=(r-1)a\ge1$), each vertex spectrum $[s_v,s_v+d-1]$ meets every residue class modulo~$d$ once, so colors $\equiv0\pmod d$ form a $1$-factor and $ra$ is even. When $2\mid ra$ (being $r$-partite, $K_{a,\ldots,a}$ is $K_{r+1}$-free), \eqref{eq:turanexact} at $n=ra$ gives $W(K_{a,\ldots,a})\le M_r(ra)=2(r-1)a-D(r)$. Conversely, for even $r$, Lemma~\ref{lem:layer}\textup{(a)} ($k=L=a$) applied to an optimal coloring of $K_r$ constructs $K_r[\overline{K}_a]=K_{a,\ldots,a}$ with span $(2r-2-D(r))+2(r-1)(a-1)=2(r-1)a-D(r)$; for odd $r$ and even $a$, Lemma~\ref{lem:layer}\textup{(a)} ($k=L=a/2$) applied to the coloring of $K_{2,\ldots,2}$ in the proof of Theorem~\ref{thm:turan} constructs $K_{2,\ldots,2}[\overline{K}_{a/2}]=K_{a,\ldots,a}$ with span $(4r-4-D(r))+2(2r-2)(a/2-1)=2(r-1)a-D(r)$. Using Theorem~\ref{thm:algorithm} to color $K_r$ or $K_{2r}$ in $O(r^2)$ time, finding and deleting a common-color matching in $O(r^2)$ time when $r$ is odd, and outputting the blow-up edges takes $O((ra)^2)$ time.
\end{proof}
Corollary~\ref{cor:multipartite} answers \cite[Problem~3]{PetBal}. Earlier lower bounds include $(\tfrac32 r-1)a-1$ whenever $ra$ is even \cite[Theorem~8]{PetBal} and $(2r-p-q)a-1$ when $r=p2^q$ with $p$~odd and $q\ge1$ \cite[Theorem~4]{KaP06}, \cite[Theorem~11]{PetBal}, while Shao et al.\ \cite[Table~1]{SLWWZ20} exhibited colorings of $K_{a,a,a,a}$ of span $6a-2$ for $a\in\{2,3,4\}$. On the upper-bound side, Muradyan \cite[Theorem~4 and p.~22]{Mur22} proved $W(K_{a,\ldots,a})\le2(r-1)a-1$ and conjectured that equality holds only for $r=2$, subsequently establishing $W(K_{a,\ldots,a})\le2(r-1)a-2$ for $r\ge3$ \cite[Theorem~2.1.4]{MurThesis} and $W(K_{2m,2m,2m})=8m-2$ \cite[Theorem~2.2.6]{MurThesis}; Corollary~\ref{cor:multipartite} recovers this $r=3$ value, establishes $W(K_{a,a,a,a})=6a-2$ for every $a\ge1$ at $r=4$, and improves $2(r-1)a-2$ by $D(r)-2$ for every $r\ge5$.

\begin{corollary}[Exact $K_4$-free span]\label{cor:K4free}
For $n\ge3$, $M_3(n)=\floor{(4n-6)/3}$, and $M_3(2)=1$.
\end{corollary}
\begin{proof}
Since $3\T(1/3)=2$, $h(0)=0$, and $h(1/3)=h(2/3)=1/9$, we have $6h(n/3)/n\le 2/(3n)\le 2/9<1/3$ for $n\ge3$, so \eqref{eq:turanupper} gives $M_3(n)\le\floor{4n/3-2+2/(3n)}=\floor{(4n-6)/3}$. Theorem~\ref{thm:turan} (and $K_{2a,2a,2a}$; cf.\ \cite[Theorem~2.2.6]{MurThesis}) covers $6\mid n$. For $n=6L+3$ ($L\ge0$), color $K_{2,2,2}$ on $\{a,b,c,d,e,f\}$ with parts $\{a,f\},\{b,c\},\{d,e\}$ by
\[
 1{:}\,ab,\quad 2{:}\,ac,bd,\quad 3{:}\,ad,be,cf,\quad 4{:}\,ae,bf,cd,\quad 5{:}\,ce,df,\quad 6{:}\,ef.
\]
The spectra are $[1,4]$ at $a,b$, $[2,5]$ at $c,d$, and $[3,6]$ at $e,f$, and at each vertex the colors of edges to $\{d,e,f\}$ form a nonempty upper subinterval ($[3,4],[2,4],[3,5],[5],[6],[5,6]$). Apply Lemma~\ref{lem:layer}\textup{(a)} to this $4$-regular coloring with $L+1$ layers and $k=\min(2,L+1)$, then delete $\{a,b,c\}$ from layer~$0$: every surviving vertex retains a contiguous spectrum, layer~$0$ uses $[5,6]$ (and for $L\ge1$, retained interface $0$--$1$ uses $[6,10]$ while layer~$1$ starts at $9$), and subtracting $4$ from all colors gives a $3$-partite graph on $6L+3$ vertices with span $8L+2=(4n-6)/3$. For $3\nmid n$ ($n\ge4$), attach one or two pendant edges of consecutive new colors to the preceding multiple of~$3$; $M_3(2)=1$ is immediate.
\end{proof}

\section{A window degree inequality and the odd-order problem}\label{sec:degree}
Returning to the refined event path $(A_x,B_x,b_x)$ of Lemma~\ref{lem:refine}, Remark~\ref{rem:relax} shows that resolving the odd-order sandwich requires constraints beyond the real triangular capacities, such as the following degree bound across overlapping active sets.

\begin{theorem}[Window degree inequality]\label{thm:window}
For all integers $1\le x\le y<n$ with $y-x<b_x+b_y$,
\begin{equation}\label{eq:window}
 \sum_{i=x}^y\lambda_i\le \min\{\Delta(G),\,y-x+b_x+b_y-1\}.
\end{equation}
\end{theorem}
\begin{proof}
Since $y-x<b_x+b_y$, we have $|A_x|=x+b_x>y-b_y=|B_y|$, so some vertex $v$ belongs to $A_x\setminus B_y$. For every color with coordinate $i\in[x,y]$, nesting gives $v\in A_x\setminus B_y\subseteq A_i\setminus B_i=S_i$, so $v$ is matched in that color to a distinct neighbor in $(A_y\setminus B_x)\setminus\{v\}$. The number of such colors is at most $\deg(v)\le\Delta(G)$ and at most $|(A_y\setminus B_x)\setminus\{v\}|=(y+b_y)-(x-b_x)-1=y-x+b_x+b_y-1$.
\end{proof}

\begin{proposition}\label{prop:eleven}
$M(11)=15=\W(11)-1$.
\end{proposition}
\begin{proof}
Theorem~\ref{thm:extremal} gives $M(11)\ge15$. Suppose $G$ on $n=11$ vertices admits an interval $16$-coloring. Since $\W(n')\le\W(10)=14$ for $n'\le10$, $G$ has no isolated vertices and $b_x\ge1$ for $1\le x\le10$. Put $U_i=U(i)$ and $V_i=V_{11}(i)$. Because $U_1+U_{10}=20-16=4$ and reversing colors ($t\mapsto17-t$) reflects coordinates ($i\mapsto11-i$, exchanging $U_1$ and $U_{10}$), we may assume $U_1\le2$. Then $Z_i:=U_i+(2-U_1)i=2i-C(i)$ is integer-valued, preserves $\Delta_b$, and satisfies $Z_i\ge V_i$, $Z_0=0$, $Z_1=2$, and $Z_{10}-Z_{11}=2$.

From $2V_i-V_{2i\bmod 11}=\min(i,11-i)$ and $V_{11-i}=V_i$, we find $31V_i=(59,87,100,112,107)$ for $i=1,\ldots,5$; integrality of $Z_i\ge V_i$ gives $Z_2\ge3$ and $Z_i\ge4$ for $3\le i\le8$. At $i=1$, $b_1=1$ gives $Z_2\le2Z_1-1=3$, so $Z_2=3$. Since $\Delta_1Z(2)\le6-2-4=0<1$, we have $b_2=2$, giving $Z_4\le2Z_2-2=4$ and hence $Z_4=4$. At $i=4$, steps $b=1,2,3$ give $\Delta_bZ(4)\le8-(4,3,2)-4=(0,1,2)<b$, forcing $b_4=4$ and $Z_8\le2Z_4-4=4$, so $Z_8=4$.

On the right, $b_{10}=1$ gives $Z_9-Z_{10}\le(Z_{10}-Z_{11})-1=1$. If $b_9=1$, then $2Z_9-Z_8-Z_{10}\ge1$ and $Z_9-Z_{10}\le1$ force $Z_9\ge Z_8=4$ and $Z_{10}\ge3$; since $|b_9-b_8|\le1$, we have $b_8\in\{1,2\}$, contradicting $\Delta_1Z(8)\le8-4-4=0$ and $\Delta_2Z(8)\le8-4-3=1$. Hence $b_9=2$. Now $9-4=5<b_4+b_9=6$, so Theorem~\ref{thm:window} gives $\sum_{i=4}^9\lambda_i\le10$, whence
\[
 2\le\sum_{i=4}^9\delta_i=\sum_{i=4}^9\Delta_1Z(i)=(Z_4-Z_3)+(Z_9-Z_{10})\le0+1=1,
\]
a contradiction.
\end{proof}

\begin{remark}
The integer triangular relaxation at $n=11$ still has optimum $16$: taking $b_x=\min(x,11-x)$ and $(\lambda_1,\ldots,\lambda_{10})=(1,2,1,2,3,1,1,3,1,1)$ satisfies the outer inequality of \eqref{eq:tent} for every $1\le x\le10$ with sum $16$, while violating \eqref{eq:window} on $[4,9]$ ($\lambda_4+\cdots+\lambda_9=11>10$). Thus $n=11$ separates the real triangular optimum $20-118/31$, the integer triangular optimum $16$, and the true graph optimum $M(11)=15$.
\end{remark}

\paragraph{Concluding perspective}
Comparing active-set potentials with the Takagi function and packing regular prefix subdigraphs in $\vec G_L^\circ$ resolve the maximum-span problem at all even orders, together with its directed Latin-square counterpart at all orders and its clique-restricted and balanced multipartite extensions. Characterizing which odd orders satisfy $M(n)=\W(n)$ (beginning at $n=15$), and determining the remaining non-divisible cases of $M_r(n)$, are natural directions for further work.

\section*{Declaration of generative AI and AI-assisted technologies in the manuscript preparation process}

The author conceived the research, carried out the principal mathematical work, and developed the core ideas and proof strategies. Throughout the research process, the author provided mathematical guidance, directed the investigation, and critically refined the arguments.

OpenAI's ChatGPT (including GPT-6.2) and Google's Gemini 4 Carbon were used as research assistants, primarily to assist with mathematical exploration, proof verification, computational implementation, and manuscript preparation under the author's direction.

The author reviewed and refined the resulting work and takes full responsibility for the content, accuracy, originality, and integrity of the manuscript.

\section*{Funding}
This research did not receive any specific grant from funding agencies in the public, commercial, or not-for-profit sectors.

\section*{Declaration of competing interest}
The author declares no known competing financial interests or personal relationships that could have appeared to influence the work reported in this paper.

\section*{Data and code availability}
The supplementary script \texttt{construct.py} implements the deterministic $O(n^2)$ directed vertex-level construction for both $K_n$ (even $n$) and extremal constant-zero-diagonal Latin squares (all $n\ge1$), and \texttt{verify.py} provides a standalone $O(n^2)$ certificate verifier (with regression suite \texttt{test.py}). Complexity bounds apply to in-memory integer arrays in the word-RAM model; text CSV serialization adds decimal formatting overhead. An earlier undirected version is archived at \url{https://doi.org/10.5281/zenodo.24588731}. All theorems in the paper are proved analytically without reliance on computation.

\end{document}